\documentclass[11pt,oneside]{article}
\usepackage[letterpaper,margin=25mm]{geometry}
\ifdefined\pdfgentounicode
  \input{glyphtounicode.tex}
  \InputIfFileExists{glyphtounicode-cmex.tex}{}{}
\fi
\usepackage{amsmath,amssymb,amsthm}
\usepackage{array,booktabs,placeins}
\usepackage[utf8]{inputenc}

\theoremstyle{plain}
\newtheorem{theorem}{Theorem}[section]
\newtheorem{proposition}[theorem]{Proposition}
\newtheorem{lemma}[theorem]{Lemma}
\newtheorem{corollary}[theorem]{Corollary}
\newtheorem{definition}[theorem]{Definition}

\theoremstyle{definition}
\newtheorem{example}[theorem]{Example}

\theoremstyle{remark}
\newtheorem{remark}[theorem]{Remark}
\newtheorem*{unnumberedremark}{Remark}
\newcommand{\Fa}{F_{+}}
\newcommand{\Fm}{F_{\cdot}}
\newcommand{\Ha}{H_{+}}
\newcommand{\Hm}{H_{\cdot}}
\newcommand{\bF}{\mathbb{F}}
\newcommand{\Z}{\mathbb{Z}}
\newcommand{\gen}[1]{\langle #1\rangle}
\DeclareMathOperator{\Aut}{Aut}
\DeclareMathOperator{\GL}{GL}
\DeclareMathOperator{\ord}{ord}

\DeclareMathOperator{\im}{im}
\DeclareMathOperator{\rad}{rad}

\newcommand{\id}{\mathrm{id}}

\makeatletter
\def\ps@manuscript{%
  \def\@oddhead{\hfil{\small FINITE BI-FROBENIUS SKEW BRACES}\hfil}%
  \def\@evenhead{\hfil{\small G\"UL\.IN ERCAN}\hfil}%
  \def\@oddfoot{\hfil\thepage\hfil}%
  \let\@evenfoot\@oddfoot}
\makeatother
\title{\MakeUppercase{Finite Bi-Frobenius Skew Braces}}
\author{G\"UL\.IN ERCAN}
\date{}

\usepackage{xcolor}
\definecolor{refblue}{RGB}{0,68,170}
\usepackage[colorlinks=true,allcolors=refblue,unicode,pdfencoding=auto]{hyperref}
\usepackage[nameinlink]{cleveref}
\newcommand{\namedref}[2]{\hyperref[#2]{#1~\ref*{#2}}}
\newcommand{\namedeqref}[2]{\hyperref[#2]{#1~\textup{(\ref*{#2})}}}
\renewcommand{\eqref}[1]{\hyperref[#1]{\textup{(\ref*{#1})}}}
\begin{document}
\maketitle

\begin{abstract}
We call a finite skew brace \emph{bi-Frobenius} if its additive and
multiplicative groups are both Frobenius groups. We prove that in every
such brace the multiplicative Frobenius kernel is contained in the
additive Frobenius kernel and is both an ideal of the brace and a
characteristic Hall subgroup of each of its two groups. A finite
bi-Frobenius skew brace is left nilpotent if and only if it is trivial.
If the additive Frobenius complement has even order, the multiplicative
kernel carries a commutative ring structure with zero triple products.
Solvability of the additive group implies solvability of the
multiplicative group. We construct an example in which the
multiplicative group is solvable and the additive group is perfect.

For a fixed additive Frobenius group with cyclic kernel, we determine
all possible multiplicative Frobenius groups and count the brace
isomorphism classes for each pair, including pairs with unequal kernel
orders. When the kernels coincide, we give a representative of
each class for the fixed additive group. Let $A$ and $M$ be Frobenius groups of
the same order, with $A$ having cyclic kernel of order $n$. An
$M$-Galois extension admits a Hopf--Galois structure of type $A$ if and
only if the Frobenius kernel of $M$ is cyclic of order dividing $n$.

Let $p$ and $q$ be distinct primes and put $d=\ord_q(p)$. For every integer $m\geq 1$, the two Frobenius kernels
of a bi-Frobenius skew brace of order $p^{md}q$
coincide, and their common kernel $F$ satisfies
$F^{m+1}=0$ in its left series. We classify the braces in
which $(F,+)$ is abelian and $F*F=0$, and obtain a full classification
in order $p^dq$, where $F$ is necessarily elementary abelian. We also
classify all bi-Frobenius skew braces with complements of order two by
means of symmetric biadditive maps. In this family, the additive group
of the common kernel can be any nontrivial finite abelian group of odd
order.
\end{abstract}



\section{Introduction}

A skew brace is a triple $X=(X,+,\cdot)$ such that $(X,+)$ and
$(X,\cdot)$ are groups and $x\cdot(y+z)=x\cdot y-x+x\cdot z$ for all $x,y,z\in X$. Its associated homomorphism is
$\lambda\colon(X,\cdot)\to\Aut(X,+)$,
$\lambda_x(y)=-x+x\cdot y$. We use $0$ for the common identity and for the trivial subgroup of $X$,
and $x^{-1}$ for the multiplicative inverse of $x$. We define the \emph{star product} by
$x*y=\lambda_x(y)-y=\lambda_x(y)+(-y)$,
where $-y$ denotes the inverse of $y$ in $(X,+)$.

Let $H$ and $F$ be nontrivial finite groups, and suppose
that $H$ acts by automorphisms on $F$. We call this action
a \emph{Frobenius action} if $C_F(h)=1$ for every
$1\ne h\in H$.

A finite group $G$ is a \emph{Frobenius group} if
$G=F\rtimes H$ for a Frobenius action of $H$ on $F$.
We call $F$ the \emph{Frobenius kernel} and $H$ a
\emph{Frobenius complement}.

A finite group $G$ is a \emph{$2$-Frobenius group} if it has normal
subgroups $K$ and $L$ with $1<K<L<G$ such that $L$ is a Frobenius
group with kernel $K$ and $G/K$ is a Frobenius group with kernel
$L/K$. We call $K$ the \emph{lower kernel} and $L/K$ the
\emph{upper kernel}.

A basic question about a finite skew brace is how its additive group
restricts its multiplicative group, and conversely. In Hopf--Galois
theory the corresponding existence question is which Galois groups
admit a Hopf--Galois structure of a given type \cite[Appendix~A]{SV}.
Much is known when the additive group is nilpotent
\cite{CSV}, and for bi-skew and two-sided skew braces
\cite{StefTrapp,TrappTwo}. We now turn to Frobenius groups.
Their centre is trivial, and their kernel and complement have coprime
orders.

Motivated by the classification of bidihedral skew braces in
\cite{KT}, we make the following definition.

\begin{definition}
A finite skew brace $X$ is \emph{bi-Frobenius} if both $(X,+)$ and
$(X,\cdot)$ are Frobenius groups.
\end{definition}

Bi-Frobenius examples occur in the classifications of skew braces of
orders $pq$ and $p^2q$ \cite{AB1,AB2,CCD,Crespo}. In square-free order,
Alabdali and Byott counted the braces for each pair of group structures
\cite{ABy}. In arbitrary order, we first ask how the brace identity
relates the two Frobenius kernels.

Write $(X,+)=F_+\rtimes H_+$ and $(X,\cdot)=F_{\cdot}\rtimes H_{\cdot}$.
We prove that $F_{\cdot}\leq F_+$ and that $F_{\cdot}$ is a
Hall ideal characteristic in both groups (\namedref{Theorem}{thm:containment}).
To exclude $F_+<F_{\cdot}$, we construct a 2-Frobenius group whose
lower kernel is a nonzero abelian quotient of $(F_+,+)$ and apply
Mazurov's fixed-point theorem to a second action on that quotient.
The kernels coincide if $F_+$ has prime-power order or $|H_{\cdot}|$
is prime (\namedref{Corollary}{cor:consequences}). Strict containment
$F_{\cdot}<F_+$ first occurs in order $42$,
and in order $150$ if $(F_+,+)$ is noncyclic
(\namedref{Examples}{ex:42} and~\ref{ex:noncyclic-150}). If $\Fm<\Fa$, then $(\Fa,\cdot)$ is again a Frobenius group, with
kernel $\Fm$, and $|\Fa:\Fm|$ divides $|\Fm|-1$ (\namedref{Proposition}{prop:strict}).
In all cases the Fitting subgroup of
$\Gamma_X=(X,+)\rtimes_\lambda(X,\cdot)$ is
$(\Fa,+)\rtimes_\lambda(\Fm,\cdot)$ (\namedref{Corollary}{cor:fitting-gamma}).

A bi-Frobenius skew brace is left nilpotent if and only if it is
trivial (\namedref{Theorem}{thm:left-nilpotent}). Bi-skewness, two-sidedness and $\lambda$-homomorphicity each
force the kernels to coincide (\namedref{Corollary}{prop:global-types}). If $|H_+|$ is even, addition and the
star product make $F_{\cdot}$ a commutative ring with zero triple
products (\namedref{Theorem}{thm:even-ring}). Unequal kernels force both groups to be solvable.
Solvability of the additive group always implies solvability of the
multiplicative group, and the converse first fails in order $14520$
(\namedref{Section}{sec:common-kernel}).

Fix an additive Frobenius group with cyclic kernel of order $n$ and
complement of order $m$. A Frobenius group of the same order occurs as
the multiplicative group exactly when its kernel is cyclic of order
$b\mid n$. Equivalently, for a Frobenius group $M$ of order $nm$, an
$M$-Galois extension admits a Hopf--Galois structure of the fixed
additive type exactly when the kernel of $M$ is cyclic of order
dividing $n$ (\namedref{Proposition}{prop:cyclic-kernel-pairs}). For each such pair the number of classes is
$2^{\omega(n)}\varphi(m)s/\operatorname{rad}(s)$, where $s=n/b$,
$\omega(n)$ counts the distinct prime divisors of $n$, and
$\operatorname{rad}(s)$ is the product of the distinct primes dividing $s$,
with $\operatorname{rad}(1)=1$. For square-free orders this is the count of \cite{ABy}. When the kernels coincide, there are $(2\varphi(m))^{\omega(n)}$ brace isomorphism classes for the fixed additive group
(\namedref{Section}{sec:cyclic}).

Let $p\ne q$ be primes and put $d=\ord_q(p)$.
For a bi-Frobenius skew brace of order $p^{md}q$
with $m\geq 1$, the common kernel $F$ has order $p^{md}$.
Writing $F^1=F$ and $F^{i+1}=F*F^i$, we prove that
$|F^{i+1}|\leq p^{(m-i)d}$ for $0\leq i\leq m$
(\namedref{Theorem}{thm:prime-kernel-series}). Examples attain all
these bounds for $1\leq m<q$. When $(F,+)$ is abelian and $F*F=0$,
we describe the braces by endomorphisms of $F$ and determine when two
sets of endomorphisms give isomorphic braces
(\namedref{Theorem}{thm:prime-trivial-kernel}). For $m=1$ the kernel
is necessarily elementary abelian and both complements act irreducibly.
In this case we give representatives and count all the classes
(\namedref{Theorem}{thm:minimal-order}). Exactly $q$ classes are bi-skew, two are two-sided, and $q-1$ are
right nilpotent (\namedref{Corollary}{cor:minimal-types}). The count agrees with
\cite{AB1} for $d=1$ and with \cite{CCD} for $d=2$ and odd $p$.
Finally, when both complements have order two, two symmetric
biadditive maps between finite abelian groups of odd order determine
the brace up to the equivalence in \namedref{Theorem}{thm:inv-bilinear}.

In this family, the additive group of the common kernel can be any
nontrivial finite abelian group of odd order. For cyclic kernels the
classification recovers the count for odd kernel order in
\cite[Theorem~1.1]{KT}. For the common kernel $F$, put $R=(F,+,*)$ and
$L=\lambda_h|_F$, where $h$ is the nonidentity element
of a multiplicative complement. Then $L^2=I$, and the
brace is bi-skew exactly when $L$ fixes $R^2$ pointwise.
It is two-sided exactly when $R^2=0$
(\namedref{Theorem}{thm:inv-types}).
For each odd prime $p$, the orders $2p^2$ and $2p^3$ give seven and
twenty-two classes, respectively
(\namedref{Corollaries}{cor:order-two-p-square} and~\ref{cor:order-two-p-cube}).

\namedref{Table}{tab:scope} lists the families we classify and the cases that
remain open.

\subsection*{Preliminaries}

Throughout, all groups and skew braces are finite.
For $g,h\in G$ put $[g,h]=ghg^{-1}h^{-1}$. For subgroups $U,V$ of $G$,
write $[U,V]=[V,U]$ for the subgroup generated by all $[u,v]$ with
$u\in U$ and $v\in V$. Write $G'=[G,G]$ for the derived subgroup
and $\gamma_1(G)=G$, $\gamma_{i+1}(G)=[\gamma_i(G),G]$ for the lower central series.
If $G=N\rtimes H$, then
$G'=[N,G]H'$ and $N\cap G'=[N,G]$, since the image of $N$ is
central in $G/[N,G]$ and $N\cap H=1$.
We use the standard terminology of skew braces \cite{GV}.

A subgroup
$I$ of $(X,+)$ is a \emph{left ideal} if $\lambda_x(I)=I$ for every
$x\in X$, a \emph{strong left ideal} if also
$I\trianglelefteq(X,+)$, and an \emph{ideal} if in addition
$I\trianglelefteq(X,\cdot)$.  An ideal $I$ of $X$ is called a Hall ideal if
$\gcd(|I|,|X:I|)=1$. Every left ideal is a subgroup of
$(X,\cdot)$. Every characteristic subgroup of $(X,+)$ is a left ideal, because each
$\lambda_x$ is an automorphism of $(X,+)$.

 For an ideal $I$, the quotient $X/I$ is a skew brace. We denote the lambda map of the
quotient brace $B=X/I$ by $\lambda^B$. Thus
$
\lambda^B_{\bar x}(\bar y)=\overline{\lambda_x(y)}
\quad(x,y\in X),
$
where bars denote images in $X/I$.
 For a skew brace $A$, its \emph{derived ideal} is
the smallest ideal $I$ of $A$ such that $(A/I,+)$ is abelian
and the two operations on $A/I$ coincide.

We call $X$ \emph{bi-skew} if $(X,\cdot,+)$ is also a skew brace,
and \emph{two-sided} if
$(x+y)\cdot z=x\cdot z-z+y\cdot z$ for all $x,y,z$.
It is \emph{$\lambda$-homomorphic} if
$\lambda_{x+y}=\lambda_x\lambda_y$.
We use the subscripts $+$ and $\cdot$ to distinguish commutators in
the additive and multiplicative groups of $X$.
For subsets $U,V$ of $X$, the product $U*V$ is the additive subgroup
generated by the elements $u*v$ with $u\in U$ and $v\in V$.
In $\Gamma_X=(X,+)\rtimes_\lambda(X,\cdot)$ we have
$[(0,u),(v,0)]=(\lambda_u(v)-v,0)=(u*v,0)$.
Thus for $U\leq(X,\cdot)$ and $V\leq(X,+)$ we have
$U*V=[V,\lambda(U)]$, where the commutator is taken in
$(X,+)\rtimes\lambda(X)$.
We use the left series $X^1=X$, $X^{k+1}=X*X^k$ and the right
series $X^{(1)}=X$, $X^{(k+1)}=X^{(k)}*X$.
The brace is \emph{left nilpotent} or \emph{right nilpotent} if the
corresponding series reaches $0$. A skew brace is \emph{strongly nilpotent}
exactly when it is both left and right nilpotent \cite[Theorem~2.30]{CSV}.

A skew brace is \emph{trivial} if $x\cdot y=x+y$ and \emph{almost
trivial} if $x\cdot y=y+x$ for all $x,y$. It is \emph{metatrivial}
if it has an ideal $I$ such that $I$ and $X/I$ are trivial.
It is \emph{solvable} if it has a series of ideals of $X$ from $0$ to $X$
whose factors are trivial skew braces with abelian additive group. The
length of a shortest such series is its derived length
\cite[Remark~19 and Proposition~20]{BBEJP}.
A finite skew brace is \emph{supersolvable} if it has a series from
$0$ to $X$ consisting of ideals of $X$ with factors of prime order
\cite{BBEFPT}.

For a group $G$, the \emph{holomorph} is
$\operatorname{Hol}(G)=G\rtimes\Aut(G)$. Its element $(a,\alpha)$ acts
on $G$ by $y\mapsto a\,\alpha(y)$. A subgroup of $\operatorname{Hol}(G)$ is regular if,
for every $a,b\in G$, exactly one element of the subgroup
sends $a$ to $b$.
For a skew brace $X$, the elements $(x,\lambda_x)$ form a regular
subgroup of $\operatorname{Hol}(X,+)$ isomorphic to $(X,\cdot)$.
Conversely, every regular subgroup of $\operatorname{Hol}(G)$ defines a
skew brace with additive group $G$. Two regular subgroups define
isomorphic skew braces exactly when they are conjugate under $\Aut(G)$
\cite[Theorem~4.2 and Proposition~4.3]{GV}.

Let a finite group $A$ act by automorphisms on a finite group $G$,
where $\gcd(|A|,|G|)=1$. If $N\lhd G$ is $A$-invariant and either
$A$ or $N$ is solvable, then \emph{coprime fixed-point lifting} gives
$C_{G/N}(A)=C_G(A)N/N$ \cite[Corollary~3.28]{Isaacs}. In our applications
$N$ is nilpotent or $A$ is cyclic. In particular, a fixed-point-free
automorphism of coprime order remains fixed-point-free on every
nontrivial invariant quotient. Since $A$ acts trivially on $G/[G,A]$,
taking $N=[G,A]$ gives $G=[G,A]C_G(A)$ under the same solvability
hypothesis. If $G$ is abelian,
this product is direct by Fitting's theorem \cite[Theorem~4.34]{Isaacs}.
We also use the commutator identity $[[G,A],A]=[G,A]$ \cite[Lemma~4.29]{Isaacs}.

For the following standard facts about finite Frobenius groups, see
\cite[Theorem~3.12 and Chapter~6]{Isaacs}. If $G=F\rtimes H$ is a
Frobenius group with kernel $F$, then every $H$-orbit on
$F\setminus\{1\}$ has size $|H|$. Thus $|F|\equiv1\pmod{|H|}$
and $\gcd(|F|,|H|)=1$. An element of prime order in $H$ induces
a fixed-point-free automorphism of $F$, and so $F$ is nilpotent by
Thompson's theorem. The kernel $F$ is
characteristic in $G$, and the complements are conjugate. If $N$ is a proper normal subgroup of
$F$ invariant under $H$, then the induced action of $H$ on $F/N$ is
also Frobenius. Every $x\in G\setminus F$ lies in a conjugate of $H$.
Since $C_F(x)=1$ and $\gcd(|x|,|F|)=1$, coprime action gives
$[F,x]=F$. In particular, $G'=FH'$ and every normal subgroup
of $G$ containing such an $x$ contains $F$.
If $|H|$ is even, then $H$ has a unique involution, $F$ is abelian,
and that involution inverts $F$. An odd-order Frobenius complement has
cyclic Sylow subgroups. For each prime $p$ dividing its order, it has a
unique subgroup of order $p$, which is therefore characteristic
\cite[Corollary~6.17 and Theorem~6.19]{Isaacs}.

\begin{lemma}\label{rem:two-frobenius}
The following hold.
\begin{enumerate}
\item[(1)] \leavevmode\hypertarget{part.two-frobenius.1}{}In a finite Frobenius group, the Fitting subgroup is the
Frobenius kernel.
\item[(2)] \leavevmode\hypertarget{part.two-frobenius.2}{}Let $G$ be a $2$-Frobenius group with lower kernel $K$ and
upper kernel $L/K$. Then $1<K<L<G$ is the upper Fitting series of $G$,
and so $G$ has Fitting height three. Moreover, $G/L$ is cyclic and $K$ is
noncyclic.
\end{enumerate}
\end{lemma}

\begin{proof}
In a finite Frobenius group $A$, the Fitting subgroup
$\operatorname{Fit}(A)$ equals the kernel $N$. Indeed, $N$ is a
nilpotent normal Hall subgroup of $A$. If $\operatorname{Fit}(A)>N$, it has a nontrivial
Sylow subgroup of order coprime to $|N|$. By nilpotence this subgroup
centralizes $N$, contrary to the Frobenius action.

Now let $G$ be $2$-Frobenius and use $K$ and $L$ as in the definition.
Put $D=\operatorname{Fit}(G)$. Then $K\leq D$ and
$D/K\leq\operatorname{Fit}(G/K)=L/K$. Thus $D$ is a nilpotent
normal subgroup of $L$, and so $D\leq\operatorname{Fit}(L)=K$ and $D=K$.
Since $L/K$ is isomorphic to a Frobenius complement of $L$, the
facts recalled above give a characteristic subgroup $P$ of prime
order in $L/K$. A complement in $G/K$ acts faithfully on $P$, and so
$G/L$ embeds in the cyclic group $\operatorname{Aut}(P)$.
Hence $1<K<L<G$ is the upper Fitting series of $G$, and $G$ has
Fitting height three.

Since $G/K$ is Frobenius with cyclic complement, $(G/K)'=L/K$.
If $K$ were cyclic, conjugation would give a homomorphism
$G/K\to\Aut(K)$ with abelian image. Its kernel would contain
$L/K$, contradicting the faithful action of $L/K$ on $K$.
Thus $K$ is noncyclic.
\end{proof}

\section{Containment of the Frobenius kernels}\label{sec:containment}

Throughout, write $(X,+)=\Fa\rtimes\Ha$ and
$(X,\cdot)=\Fm\rtimes\Hm$.
We prove the following theorem in the next two subsections.

\begin{theorem}[Kernel containment]\label{thm:containment}
Every finite bi-Frobenius skew brace satisfies $\Fm\leq\Fa$.
Moreover, $\Fm$ is characteristic in both groups and is a
nonzero proper Hall ideal of $X$.
\end{theorem}

\subsection{The intersection and comparability}

For a finite group $G$, let $\pi(G)$ be its set of prime divisors.
For a prime set $\sigma$, write $|G|_\sigma$ for the
$\sigma$-part of $|G|$, and $O_\sigma(G)$ for its largest
normal $\sigma$-subgroup. Put $F_0=\Fa\cap\Fm$ and
$\sigma=\pi(\Fa)\cap\pi(\Fm)$.

\begin{lemma}\label{lem:strongleft}
The subgroup $\Fa$ is a strong left ideal of $X$. In
particular, $\Fa$ is a subgroup of $(X,\cdot)$.
\end{lemma}

\begin{proof}
Since $\Fa$ is characteristic in $(X,+)$, it is normal and
invariant under every $\lambda_x$. Thus $\Fa$ is a strong left
ideal and hence a subgroup of $(X,\cdot)$.
\end{proof}

\begin{lemma}\label{lem:intersection}
We have $F_0\ne0$.
\end{lemma}

\begin{proof}
The Frobenius congruences give $|\Fa|>|\Ha|$ and $|\Fm|>|\Hm|$
\cite[Lemma~6.1]{Isaacs}. Hence both kernels have order greater
than $\sqrt{|X|}$. In $(X,\cdot)$ we therefore have
$|\Fa\cap\Fm|=|\Fa||\Fm|/|\Fa\Fm|\geq|\Fa||\Fm|/|X|>1$.
\end{proof}
\begin{proposition}\label{prop:hall}
The intersection $F_0$ is the unique Hall $\sigma$-subgroup of
both groups, is characteristic in both, and is an ideal of $X$.
Moreover,
$F_0=O_\sigma(X,+)=O_\sigma(X,\cdot)$ and
$|F_0|=\gcd(|\Fa|,|\Fm|)=|X|_\sigma>1$.
\end{proposition}

\begin{proof}
Put
$
E=O_\sigma(\Fa,+)$ and $P=O_\sigma(\Fm,\cdot).
$
Both Frobenius kernels are characteristic nilpotent Hall subgroups.
Hence $E$ and $P$ are characteristic in their respective groups, with
$
|E|=|P|=|X|_\sigma=\gcd(|\Fa|,|\Fm|).
$
In particular, $P$ is a normal multiplicative Hall $\sigma$-subgroup,
and so it contains every multiplicative $\sigma$-subgroup.
Since $E$ is additively characteristic, it is a left ideal and
hence a multiplicative subgroup. Thus $E\leq P$, and equality
follows from their equal orders.

We now have $E=P\leq F_0$. In $(X,\cdot)$ the order of $F_0$
divides both $|\Fa|$ and $|\Fm|$, hence divides $|E|$.
Thus $F_0=E=P$, the unique Hall $\sigma$-subgroup of each group.
It is characteristic in both groups, hence $\lambda$-invariant
and normal in both. It is therefore an ideal, nonzero by
\namedref{Lemma}{lem:intersection}.
\end{proof}
\begin{lemma}\label{thm:comparable}
The kernels are comparable: $\Fa\leq\Fm$ or $\Fm\leq\Fa$.
\end{lemma}

\begin{proof}
Suppose that neither kernel contains the other.
Then $F_0$ is proper in both kernels.
Passing to $X/F_0$ preserves the two Frobenius actions by
coprime fixed-point lifting, with nonzero kernels
$\Fa/F_0$ and $\Fm/F_0$.
Their intersection is zero, contrary to
\namedref{Lemma}{lem:intersection} applied to $X/F_0$.
Thus $F_0$ equals one of the two kernels.

\end{proof}
\subsection{Proof of the containment \texorpdfstring{$F_{\cdot}\leq F_+$}{F· ≤ F+}}
\label{subsec:containment-proof}

By \namedref{Lemma}{thm:comparable}, it suffices to rule out $F:=\Fa<\Fm$. Assume this inclusion throughout the subsection. Then $F=\Fa\cap\Fm$ is an ideal of $X$ by \namedref{Proposition}{prop:hall}, and $|F|$ is coprime to $|X:F|$. Put $B=X/F$ and $\bar J=\Fm/F$. Write $\bar x$ for the image of $x\in X$ in $B$.

\begin{lemma}\label{lem:reverse-quotient}
The multiplicative group $(B,\cdot)$ is Frobenius with kernel $\bar J$ and complement isomorphic to $\Hm$. The additive group $(B,+)$ is isomorphic to $\Ha$.
\end{lemma}

\begin{proof}
The additive assertion follows from $(X,+)=F\rtimes\Ha$.
Since $F$ is a Hall subgroup of the nilpotent group $(\Fm,\cdot)$,
we have $(\Fm,\cdot)=(F,\cdot)\times J$, where $J$ is the product
of the Sylow subgroups for primes not dividing $|F|$. In particular,
$J$ is characteristic in $(\Fm,\cdot)$. The quotient map identifies
$J$ with $\bar J$ and $\Hm$ with $\overline{\Hm}$. Thus
$(B,\cdot)=\bar J\rtimes\overline{\Hm}$, with the Frobenius action
of $\Hm$ restricted to $J\ne0$.
\end{proof}

For a skew brace $Y$, write $\Gamma_Y=(Y,+)\rtimes_{\lambda^Y}(Y,\cdot)$,
where each $x\in(Y,\cdot)$ acts on $(Y,+)$ by the automorphism
$a\mapsto\lambda^Y_x(a)=-x+(x\cdot a)$. If $I$ is an ideal of $Y$, the
quotient map $q:Y\to Y/I$ satisfies
$q(\lambda^Y_x(a))=\lambda^{Y/I}_{q(x)}(q(a))$. Hence the map
$(a,x)\mapsto(q(a),q(x))$ is a surjective homomorphism from $\Gamma_Y$
onto $\Gamma_{Y/I}$. Its kernel consists of the pairs $(a,x)$ with
$a,x\in I$, and so it is $\Gamma_I$. Thus the quotient map induces a
natural isomorphism $\Gamma_Y/\Gamma_I\cong\Gamma_{Y/I}$.

\begin{lemma}\label{lem:nilpotent-gamma}
Let $Y$ be a finite skew brace whose additive and multiplicative
groups are nilpotent. For each prime $p$ dividing $|Y|$, the two
groups have the same Sylow $p$-subgroup $Y_p$, and $Y_p$ is an
ideal of $Y$. Moreover, $\Gamma_{Y_p}$ is a normal Sylow
$p$-subgroup of $\Gamma_Y$. In particular, $\Gamma_Y$ is nilpotent.
\end{lemma}

\begin{proof}
By \cite[Corollary~4.3]{CSV}, $Y$ is the direct product of its
Sylow ideals $Y_p$. Thus $Y_p$ is the unique Sylow $p$-subgroup
for both operations. The lambda maps act componentwise, and so
$\Gamma_Y=\prod_{p\mid |Y|}\Gamma_{Y_p}$, where
$|\Gamma_{Y_p}|=|Y_p|^2$.
\end{proof}

We use the following result of Mazurov \cite[Lemma~1(5)(a)]{Mazurov1994}.

\begin{lemma}[Fixed points of a Frobenius complement]\label{lem:frobenius-complement-fixed-points}
Let $J\rtimes H$ be a finite Frobenius group with kernel $J$ and
complement $H$. Suppose that it acts by automorphisms on a nontrivial
finite solvable group $V$. If the action of $J$ on $V$ is Frobenius,
then $C_V(H)\ne1$.
\end{lemma}

\begin{lemma}\label{lem:reverse-two-frobenius}
There is a nonzero abelian quotient $W$ of $(F,+)$ on which $(B,\cdot)$ acts so
that $W\rtimes(B,\cdot)$ is a $2$-Frobenius group with lower kernel $W$ and upper
kernel $\bar J$. The only element of $Z(B,+)$ fixed by every lambda map of $B$ is
$0$.
\end{lemma}

\begin{proof}

Put $\Gamma=\Gamma_X$ and $T=\Gamma_F=(F,+)\rtimes_{\lambda^F}(F,\cdot)$,
with $\lambda^F_f=\lambda_f|_F\quad (f\in F).$ Then
$\Gamma/T\cong\Gamma_B$ and the subgroup
$D=F\times\{0\}=T\cap((X,+)\times\{0\})$ is normal in $\Gamma$.

Here $F=\Fa$, and so $(F,+)$ is a Frobenius kernel. Also $(F,\cdot)$ is
a subgroup of the nilpotent group $(\Fm,\cdot)$. Thus both groups of
$F$ are nilpotent, and \namedref{Lemma}{lem:nilpotent-gamma} shows that $T$ is
nilpotent. Put $P=\{0\}\times F$, $\bar T=T/T'$ and $E=DT'/T'$.
Since $T=D\rtimes P$, we have $T'=[D,T]P'$ and $D\cap T'=[D,T]$.
Hence
$E\cong D/[D,T]$. If $[D,T]=D$, then $D$ lies in every term of
the lower central series of $T$, contrary to nilpotence.
Thus $E$ is a nonzero abelian quotient of $(F,+)$.

Since $D$ is normal in $\Gamma$ and $T$ centralizes $\bar T$,
conjugation induces an action of $\Gamma/T\cong\Gamma_B$ on
$\bar T$ preserving $E$.

Let $A=(B,+)\times\{0\}$. Since the quotient map $X\to B=X/F$
restricts to an isomorphism from $\Ha$ onto $(B,+)$, for each $0\ne b\in B$,
there is a unique $h\in\Ha$ with $\bar h=b$. Conjugation by $(h,0)$ on $D$
corresponds to conjugation by $h$ on $(F,+)$, a fixed-point-free
automorphism of order coprime to $|F|$. By coprime fixed-point lifting,
$C_E((b,0))=0$. Thus the action of $A$ on $E$ is Frobenius.
Put $N=(X,+)\times\{0\}$. As $T$ and $N$ are normal in $\Gamma$,
$[T,N]\leq T\cap N=D$. Conversely, the Frobenius action gives
$D=[D,\Ha\times\{0\}]\leq[T,N]$. Passing to $\bar T$ gives
$[\bar T,A]=DT'/T'=E$, since $N$ maps onto $A$.
As $|A|$ is coprime to $|T|$, coprime action gives
$\bar T=E\oplus C_{\bar T}(A)$.
Both summands are $\Gamma_B$-invariant, the second because $A\lhd\Gamma_B$.
Let $\pi\colon T\to E$ be the quotient map $T\to\bar T$ followed
by projection onto $E$ along $C_{\bar T}(A)$.
Then $\pi(d)=dT'$ for $d\in D$ and
$\pi(\gamma t\gamma^{-1})=(\gamma T)(\pi(t))$ for $\gamma\in\Gamma$
and $t\in T$.

Consider the embeddings $s_0,s_1:(B,\cdot)\to\Gamma_B$ given by
$s_0(b)=(0,b)$ and $s_1(b)=(b,b)$.  The diagonal map $s_1$ is a homomorphism since, for all
$b,c\in B$,
\[
s_1(b)s_1(c)=(b+\lambda^B_b(c),b\cdot c)=(b\cdot c,b\cdot c)=s_1(b\cdot c).
\]
For $b\ne0$, the element $s_1(b)s_0(b)^{-1}=(b,0)$ is a nonidentity
element of $A$. Since the action of $A$ on $E$ is Frobenius,
$s_0(b)$ and $s_1(b)$ have no common nonzero fixed point in $E$.

Define homomorphisms $\rho_0,\rho_1\colon(F,\cdot)\to E$ by
$\rho_0(f)=\pi(0,f)$ and $\rho_1(f)=\pi(f,f)$, and put
$U_i=\rho_i(F)$. Since $(a,x)=(a,a)(0,a^{-1}\cdot x)$ in $T$,
we have $E=U_0+U_1$.
For $b=\bar x$, equivariance of $\pi$ gives
$s_i(b)(\rho_i(f))=\rho_i(x\cdot f\cdot x^{-1})$, by conjugating
in the corresponding copy of $(X,\cdot)$. In particular,
$[U_i,s_i(b)]=\rho_i([F,x]_\cdot)$.
As $(\Fm,\cdot)=(F,\cdot)\times J$ by the proof of
\namedref{Lemma}{lem:reverse-quotient}, we have
$[F,\Fm]_\cdot=(F,\cdot)'\leq\ker\rho_i$.
Thus $s_i(\bar J)$ centralizes $U_i$.
If $b\notin\bar J$, then $x\notin\Fm$ acts fixed-point-freely on
$(F,\cdot)$, and so $[F,x]_\cdot=F$ by coprime action.
Hence $[U_i,s_i(b)]=U_i$, and the coprime action decomposition
of the abelian group $U_i$ gives $C_{U_i}(s_i(b))=0$.

For $0\ne j\in\bar J$, we have $U_i\leq C_E(s_i(j))$ for $i=0,1$.
These centralizers intersect trivially, since any common fixed point
is fixed by $(j,0)$. As $E=U_0+U_1$, we obtain
$E=U_0\oplus U_1$ and $C_E(s_i(j))=U_i$ for $i=0,1$.

Choose distinct $i,k\in\{0,1\}$ with $U_k\ne0$, and put $W=E/U_i$.
By equivariance, $s_i(B)$ preserves $U_i$ and hence acts on $W$.
Since $C_E(s_i(j))=U_i$ for every $0\ne j\in\bar J$,
we have $C_E(s_i(\bar J))=U_i$. For each such $j$,
coprime fixed-point lifting gives
\[
 C_W(s_i(j))=(C_E(s_i(j))+U_i)/U_i=0,
\]
as $|\bar J|$ is coprime to $|E|$. Thus $W\rtimes s_i(\bar J)$ is
Frobenius with kernel $W$. This subgroup is normal in $W\rtimes s_i(B)$,
and the quotient by $W$ is Frobenius with kernel $s_i(\bar J)$. Hence
$W\rtimes s_i(B)$ is the desired $2$-Frobenius group. By \namedref{Lemma}{rem:two-frobenius}\hyperlink{part.two-frobenius.2}{(2)}, its lower
kernel $W$ is noncyclic. Since $W$ is a quotient of
$(F_+,+)$, this already rules out $F_+<F_{\cdot}$
when $(F_+,+)$ is cyclic.

Now let $h\in Z(B,+)$ be fixed by every lambda map of $B$.
Then $(h,0)$ centralizes both $A$ and $s_0(B)$, and so lies in
$Z(\Gamma_B)$. Since $s_1(h)=(h,0)s_0(h)$, the elements $s_i(h)$
and $s_k(h)$ induce the same conjugation on $\Gamma_B$.
In particular, $s_k(h)$ normalizes $s_i(\bar J)$ and hence preserves
$U_i=C_E(s_i(\bar J))$. It also preserves $U_k$, and so the natural
isomorphism $U_k\to W$ is $s_k(h)$-equivariant.

Suppose that $h\notin\bar J$, and put $R=\langle h\rangle_\cdot$.
Since $h$ lies in a Frobenius complement of $(B,\cdot)$, the group
$\bar J\rtimes R$ is Frobenius with kernel $\bar J$ and complement $R$.
Let $\bar J$ act on $W$ through $s_i$ and let $R$ act through $s_k$.
Since $s_k(h)$ and $s_i(h)$ induce the same conjugation on
$s_i(\bar J)$, these actions define an action of $\bar J\rtimes R$ on $W$.

Apply \namedref{Lemma}{lem:frobenius-complement-fixed-points} with $V=W$,
$J=\bar J$, and $H=R$. Indeed, $W$ is nonzero abelian and the action
of $\bar J$ on $W$ through $s_i$ is Frobenius. Thus
$C_W(s_k(R))\ne0$, which gives $C_W(s_k(h))\ne0$ because $h$
generates $R$. For $h\notin\bar J$ we have already shown that
$C_{U_k}(s_k(h))=0$. The $s_k(h)$-equivariant isomorphism $U_k\to W$
therefore gives $C_W(s_k(h))=0$, a contradiction.

Thus $h\in\bar J$, and $s_k(h)$ centralizes $U_k$ and hence $W$.
Now $s_i([h,B]_\cdot)=[s_i(h),s_i(B)]=[s_k(h),s_i(B)]$.
It lies in $s_i(\bar J)$ by normality of $\bar J$ in $(B,\cdot)$.
It centralizes $W$ because $s_k(h)$ acts trivially on $W$
and $s_i(B)$ acts on $W$.
Since $s_i(\bar J)$ acts faithfully on $W$, we obtain
$[h,B]_\cdot=0$, and hence $h\in Z(B,\cdot)=0$.

\end{proof}

\begin{proof}[Proof of \namedref{Theorem}{thm:containment}]
Let $p$ be the smallest prime divisor of $|B|$. By \namedref{Lemma}{lem:reverse-quotient}, $(B,+)$ is a Frobenius complement, and so it has a unique subgroup $P$ of order $p$ \cite[Theorems~6.3 and~6.19]{Isaacs}. As $P$ is characteristic in $(B,+)$, additive conjugation and the lambda maps of $B$ act on $P$. Both actions are trivial since $|B|$ is coprime to $|\Aut(P)|=p-1$.
Thus $P\le Z(B,+)$ and every lambda map of $B$ fixes $P$ pointwise. \namedref{Lemma}{lem:reverse-two-frobenius} gives $P=0$, contrary to $|P|=p$.
This rules out $\Fa<\Fm$. By \namedref{Lemma}{thm:comparable}, $\Fm\le\Fa$, and \namedref{Proposition}{prop:hall} applied to $\Fa\cap\Fm=\Fm$ gives the remaining assertions.
\end{proof}
\subsection{Consequences and unequal kernels}

\begin{corollary}\label{cor:consequences}
For a finite bi-Frobenius skew brace:
\begin{enumerate}
\item[(1)] \leavevmode\hypertarget{part.cor-consequences.1}{}$|\Hm|=|\Fa:\Fm|\,|\Ha|$, and so $|\Ha|$ divides $|\Hm|$.
\item[(2)] If $\Fa$ has prime-power order, or $|\Hm|$ is prime,
then $\Fa=\Fm$.
\item[(3)] \leavevmode\hypertarget{part.cor-consequences.3}{}The following are equivalent: $\Fa=\Fm$;
$\pi(\Fa)=\pi(\Fm)$; $|\Fa|=|\Fm|$; $|\Ha|=|\Hm|$.
\end{enumerate}
\end{corollary}

\begin{proof}
The order formula follows from the two Frobenius decompositions.
If $\Fa$ is a $p$-group, its nonzero Hall subgroup $\Fm$
contains the full $p$-part and hence equals $\Fa$.
If $|\Hm|$ is prime, \hyperlink{part.cor-consequences.1}{(1)} and $|\Ha|>1$ give
$|\Ha|=|\Hm|$, and the kernels have the same order.
The last equivalences follow from containment and the fact that
both kernels are Hall subgroups.
\end{proof}

\begin{corollary}\label{prop:ideals}
For every ideal $I$ of a finite bi-Frobenius skew brace,
\[
I\leq\Fm,\qquad\text{or}\qquad
\Fm\leq I\leq\Fa,\qquad\text{or}\qquad \Fa\leq I.
\]
If $I<\Fm$, then $X/I$ is bi-Frobenius with kernels
$\Fa/I$ and $\Fm/I$. In particular, when $\Fa=\Fm=F$,
every ideal lies in $F$ or contains $F$.
\end{corollary}

\begin{proof}
A normal subgroup of a Frobenius group lies in its kernel or
contains it. We apply this in both groups and use $\Fm\leq\Fa$.
For $I<\Fm$, coprime fixed-point lifting preserves both
Frobenius actions on the nonzero kernel quotients.
\end{proof}

The two Frobenius kernels determine the Fitting subgroup $\operatorname{Fit}(\Gamma_X)$.
When the kernels coincide and both complements are nilpotent, this description
rules out $2$-Frobenius sections of $\Gamma_X$.

\begin{corollary}\label{cor:fitting-gamma}
For every finite bi-Frobenius skew brace $X$,
$
 \operatorname{Fit}(\Gamma_X)=(F_+,+)\rtimes_\lambda(F_\cdot,\cdot).
$
If the kernels coincide and both Frobenius complements are nilpotent,
then $\Gamma_X$ has Fitting height two. In particular, no quotient of a
subgroup of $\Gamma_X$ is a $2$-Frobenius group.
\end{corollary}

\begin{proof}
More generally, let $Y$ be a finite skew brace with groups $A=(Y,+)$
and $M=(Y,\cdot)$. Suppose that $K=\operatorname{Fit}(M)$ is an
ideal of $Y$ contained in $P=\operatorname{Fit}(A)$. We show that
$\operatorname{Fit}(\Gamma_Y)=(P,+)\rtimes_\lambda(K,\cdot)$.

The kernel $\Gamma_K$ of $\Gamma_Y\to\Gamma_{Y/K}$ is normal.
Its two factors $(K,+)$ and $(K,\cdot)$ are nilpotent, and so
\namedref{Lemma}{lem:nilpotent-gamma} gives the nilpotence of $\Gamma_K$.
Also $P\times\{0\}$ is characteristic in the normal additive copy of
$A$ and is nilpotent. Thus $R=\operatorname{Fit}(\Gamma_Y)$ contains
both $P\times\{0\}$ and $\Gamma_K$, and hence their product
$(P,+)\rtimes_\lambda(K,\cdot)$.

Conversely, the projection of $R$ onto $M$ is nilpotent and normal,
and so it lies in $K$. For $(a,x)\in R$ we then have
$(0,x)\in\Gamma_K\leq R$. Thus $(a,0)=(a,x)(0,x)^{-1}$ belongs
to the intersection of $R$ with the additive copy of $A$,
a nilpotent normal subgroup of $A$. Consequently $a\in P$.
This proves the general formula.

For $Y=X$, \namedref{Lemma}{rem:two-frobenius} gives $P=\Fa$ and
$K=\Fm$, and \namedref{Theorem}{thm:containment} gives the ideal and
containment hypotheses. If $\Fa=\Fm=F$, the formula gives
$R=\Gamma_F$, and so $\Gamma_X/R\cong\Gamma_{X/F}$. When both
complements are nilpotent, so are both groups of $X/F$.
\namedref{Lemma}{lem:nilpotent-gamma} then gives the nilpotence of
$\Gamma_X/R$. Since $\Gamma_X$ contains the nonnilpotent group
$(X,+)$, its Fitting height is exactly two. Every quotient of
a subgroup has Fitting height at most two, and so none is
$2$-Frobenius by \namedref{Lemma}{rem:two-frobenius}.
\end{proof}

\begin{remark}[When the additive kernel is an ideal]\label{rem:additive-kernel-ideal}
Put $C=\Fa\cap\Hm$. Then $\Fa$ is an ideal of $X$ if and only if
$C\trianglelefteq\Hm$. Indeed, by \namedref{Lemma}{lem:strongleft}, $\Fa$ is a
strong left ideal, and so it is an ideal precisely when it is normal in $(X,\cdot)$.
Since $\Fm\leq\Fa$ by \namedref{Theorem}{thm:containment}, $\Fa$ is the full inverse
image of $C$ under the projection $(X,\cdot)=\Fm\rtimes\Hm\to\Hm$.
This proves the equivalence.

Now $|\Hm:C|=|X:\Fa|=|\Ha|$ is coprime to $|C|$, since $|C|$ divides
$|\Fa|$. Thus $C$ is a Hall subgroup of $\Hm$. If $\Hm$ is nilpotent,
then $C$ is normal in $\Hm$, and hence $\Fa$ is an ideal of $X$.
\end{remark}

\begin{proposition}\label{prop:strict}\label{prop:quotients}
Suppose that $\Fm\ne\Fa$, and put $C=\Fa\cap\Hm$ and $n=|\Fa:\Fm|>1$.
Then $(\Fa,\cdot)=\Fm\rtimes C$ is a Frobenius group with
$|C|=n$, and $n$ divides $|\Fm|-1$. Also
$(X/\Fm,+)\cong(\Fa/\Fm)\rtimes\Ha$ is Frobenius, whereas
$(X/\Fm,\cdot)\cong\Hm$ is a Frobenius complement.
These two quotient groups are not isomorphic.
If $|\Ha|$ is even, then $(\Fa,+)$ is abelian
and both $(\Fa/\Fm,+)$ and $\Ha$ are cyclic.
\end{proposition}

\begin{proof}
Since $(X,\cdot)=\Fm\rtimes\Hm$, every
$x\in\Fa$ has a unique expression $x=f\cdot h$ with $f\in\Fm$
and $h\in\Hm$. As $\Fm\leq\Fa$, we have
$h=f^{-1}\cdot x\in\Fa$, whence $h\in C$.
Thus $(\Fa,\cdot)=\Fm\rtimes C$ and $|C|=n$.

Since $C\leq\Hm$, the conjugation action of $C$ on $\Fm$ is Frobenius.
It follows that $(\Fa,\cdot)$ is a Frobenius group with kernel $\Fm$
and complement $C$. Each $C$-orbit on $\Fm\setminus\{0\}$ has size
$n$, and so $n\mid |\Fm|-1$.  The two descriptions of $X/\Fm$ follow from the
quotient map and coprime fixed-point lifting for the additive action.

The Frobenius group $(X/\Fm,+)$ has trivial centre. The Frobenius complement
$(X/\Fm,\cdot)\cong\Hm$ has nontrivial centre by the least-prime argument in
the proof of \namedref{Theorem}{thm:containment}. Hence the two quotient groups are
not isomorphic.

If $|\Ha|$ is even, then $(\Fa,+)$ is abelian of odd order.
Put $Y=\Fa/\Fm$. Then $(Y,+)$ is abelian and $(Y,\cdot)\cong C$.
Since $C$ is an odd-order subgroup of the Frobenius complement $\Hm$,
all its Sylow subgroups are cyclic. Thus $(Y,\cdot)$ is a $Z$-group
of odd order. By \cite[Theorem~C]{Damele}, $(Y,+)$ is also a
$Z$-group. Being abelian, it is therefore cyclic.

Choose a prime $p$ dividing $|Y|$. The unique subgroup $P$ of order $p$
in $(Y,+)$ is invariant under $\Ha$. The Frobenius action of $\Ha$
on $(Y,+)$ restricts to a faithful action on $P$. Thus $\Ha$ embeds
in the cyclic group $\operatorname{Aut}(P)$ and is itself cyclic.
\end{proof}

\begin{remark}\label{rem:hopf-galois}
An $M$-Galois extension admits a Hopf--Galois structure of type $A$
if and only if there is a skew brace with additive group $A$ and
multiplicative group $M$ \cite[Appendix~A]{SV}.
Hence, if a Frobenius Galois group has complement order $h$
and a Hopf--Galois structure has Frobenius type, then the
complement order of that type divides $h$, by
\namedref{Corollary}{cor:consequences}\hyperlink{part.cor-consequences.1}{(1)}.
If $h$ is prime, the two Frobenius kernels have the same order.
\end{remark}

\begin{proposition}[Square-free group pairs]\label{prop:squarefree-pairs}
Let $A,M$ be Frobenius groups of the same square-free order.
Suppose their kernel orders are $a,b$, respectively, and
$A$ has complement order $h$. A skew brace with additive group
$A$ and multiplicative group $M$ exists exactly when $b\mid a$.
In that case the number of brace isomorphism classes for this pair is
$2^{\omega(a)}\varphi(h)$.
\end{proposition}

\begin{proof}
Apply \cite[Theorem~2.2]{ABy}. Both kernels and complements are
cyclic. In that theorem's notation the trivial centres give
$z=\zeta=1$, $g=a$ and $\gamma=b$.
The count is zero unless $b\mid a$, and otherwise equals
$2^{\omega(a)}\varphi(\gcd(h',h))$, where $h'$ is the complement
order of $M$. If $b\mid a$, then $h'=ha/b$, and so $h\mid h'$.
\end{proof}

Suppose that $\Fm<\Fa$ and put $m=|\Ha|$, $s=|\Fa:\Fm|$ and
$b=|\Fm|$. By \namedref{Proposition}{prop:strict}, $(X/\Fm,+)$ is a Frobenius
group with kernel of order $s$ and complement of order $m$, and so $m\mid (s-1)$.
In $(X,\cdot)$ the kernel has order $b$ and the complement has order $ms$ by
\namedref{Corollary}{cor:consequences}\hyperlink{part.cor-consequences.1}{(1)}, and so $ms\mid (b-1)$.
Since $m\geq2$, we have $s\geq m+1\geq3$ and $b\geq ms+1\geq7$.
Thus $|X|=msb\geq42$.

\begin{example}\label{ex:42}
Let $p\equiv1\pmod6$ be prime. Take $A=C_{3p}\rtimes C_2$ and
$M=C_p\rtimes C_6$, where $C_2$ acts by inversion and $C_6$
acts faithfully. By \cite[Corollary~7.1(iv)]{ABy}, there are
exactly $2^{\omega(3p)}=4$ isomorphism classes of skew braces
with additive group $A$ and multiplicative group $M$.
The respective Frobenius kernels have orders $3p$ and $p$, and so
\namedref{Theorem}{thm:containment} gives $\Fm<\Fa$ in all four classes.
The case $p=7$ attains the lower bound $42$, and varying $p$ gives
arbitrarily large square-free orders with strict containment.\qed
\end{example}

\begin{example}\label{ex:noncyclic-150}
Apply the construction in \namedref{Remark}{rem:right-nilpotent-construction}
with $U=(\bF_{25},+)$, $D=\Z/3\Z$ and $H=\Z/2\Z$
(see \cite[Proposition~2.1]{CGRV} for the general twofold
semidirect product). Let $H$ act by inversion on $U\times D$ in
the additive group. In the multiplicative group let
$(d,h)\in D\times H$ act on $U$ by the scalar $\zeta^d(-1)^h$,
where $\zeta\in\bF_{25}^{\times}$ has order $3$. Since $U\times D$
has odd order, the action of $H$ by inversion is Frobenius.
If $(d,h)\in D\times H$ fixes a nonzero element of $U$, then
$\zeta^d(-1)^h=1$. Since $\zeta$ has order $3$ and $-1$ has order $2$,
this forces $(d,h)=(0,0)$. Thus the action of $D\times H$ on $U$
is also Frobenius. The two actions of $H$ on $U$ agree.
This gives a bi-Frobenius skew brace of order $150$ with
$\Fm=U<U\times D=\Fa$ and
$(\Fa,+)\cong C_5\times C_{15}$.

For minimality, suppose $\Fm<\Fa$ and $|X|<150$. Put
$m=|\Ha|$, $s=|\Fa:\Fm|$ and $b=|\Fm|$. Since $ms\mid(b-1)$,
we have $ms(ms+1)\leq msb=|X|<150$, and so $ms\leq11$.
Now $m\geq2$ and $m\mid(s-1)$ give $m=2$ and $s\in\{3,5\}$.
The conditions $2s\mid(b-1)$ and $2sb<150$ give
$(s,b)\in\{(3,7),(3,13),(3,19),(5,11)\}$. In each case $|\Fa|=sb$
is square-free, and so the nilpotent group $(\Fa,+)$ is cyclic.
Thus $150$ is the least order for strict containment with a
noncyclic additive kernel.\qed
\end{example}

\section{Common kernels and structural properties}\label{sec:common-kernel}

When the kernels coincide, write $\Fa=\Fm=:F$. Then $F$ is a
characteristic Hall ideal by \namedref{Theorem}{thm:containment}.
If $(X,+)\cong(X,\cdot)$, their kernels have the same order and
hence coincide by \namedref{Corollary}{cor:consequences}(3).
The converse fails (\namedref{Example}{ex:lambda-not-biskew}).
Solvability of $(X,+)$ implies solvability of $(X,\cdot)$
(\namedref{Proposition}{prop:solubility-direction}). In \namedref{Example}{ex:mixed-solubility},
the multiplicative group is solvable and the additive group is nonsolvable.

\subsection{Sylow ideals}

For the next proposition assume that $\Fa=\Fm=F$. Both groups on $F$ are nilpotent.

\begin{proposition}\label{prop:sylowideals}
For each prime $p\mid|F|$, set $F_p=O_p(F,+)$. Then $F_p=O_p(F,\cdot)$
and $F_p$ is an ideal of $X$. Consequently,
\[
(F,+)=\prod_{p\mid|F|}(F_p,+),\qquad
(F,\cdot)=\prod_{p\mid|F|}(F_p,\cdot),
\]
so $F$ is the internal direct product of the ideals $F_p$.
\end{proposition}

\begin{proof}
Since both groups of $F$ are nilpotent, \cite[Corollary~4.3]{CSV}
gives the direct product decomposition of $F$ as a skew brace.
By uniqueness, $F_p$ is characteristic in both groups of $F$ and
hence in both groups of $X$, since $F$ is characteristic in each.
Thus $F_p$ is normal in both groups of $X$ and invariant under
every $\lambda_x$, and so it is an ideal of $X$.
\end{proof}

\subsection{Left nilpotency and equality of the Frobenius kernels}

We give sufficient conditions for the two Frobenius kernels to coincide.
 We first recall how the lambda maps
characterize bi-skewness.

\begin{lemma}[Bi-skew and $\lambda$-homomorphic braces]
\label{lem:lambda-types}
A skew brace $X$ is bi-skew if and only if
$\lambda_{\lambda_x(y)}=\lambda_x\lambda_y\lambda_x^{-1}$
for all $x,y\in X$ \cite[Theorem~3.1]{CarantiBi}. Suppose that $X$ is $\lambda$-homomorphic and put $N=\ker\lambda$.
Then $N$ is an ideal of $X$, and both $N$ and $X/N$ are trivial
skew braces \cite[Theorem~2.12]{BNY}. Moreover, $X^{(3)}=0$
\cite[Theorem~3.13]{StefTrapp}. In this case, $X$ is bi-skew if
and only if $\im\lambda$ is abelian \cite[Lemma~3.7]{CarantiBi}.
\end{lemma}

\begin{theorem}\label{thm:left-nilpotent}
A finite bi-Frobenius skew brace is left nilpotent if and only if
it is trivial.
\end{theorem}

\begin{proof}
If $X$ is trivial, then $X^2=0$. Conversely, suppose that $X$ is
left nilpotent. By \namedref{Lemma}{lem:strongleft}, $\Fa$ is a
subbrace and hence left nilpotent, since $(\Fa)^i\leq X^i$ for all $i$.
As $(\Fa,+)$ is nilpotent, so is $(\Fa,\cdot)$ by
\cite[Theorem~4.8]{CSV}. Thus $\Fa=\Fm=:F$, since otherwise
\namedref{Proposition}{prop:strict} would make $(\Fa,\cdot)$ a
Frobenius group with trivial centre.

Put $Q=\lambda(\Hm)$ and $W=[F,Q]$. Since $|Q|$ divides $|\Hm|$,
it is coprime to $|F|$. Hence $W=[W,Q]$ by coprime action. Thus $W\leq X^i$ implies
$W=[W,Q]\leq X*X^i=X^{i+1}$. By induction $W$ lies in every term
of the left series, and so $W=0$.

By \cite[arXiv version, Lemma~2.2]{WangFrob}, every automorphism of $(X,+)$
fixing $F$ pointwise is conjugation by an element of $Z(F,+)$.
Hence $|Q|$ divides $|Z(F,+)|$, and coprimality gives $Q=1$.
Thus $\Hm\leq\ker\lambda$ and, by normality,
$F=[F,\Hm]_\cdot\leq\ker\lambda$. Hence $X$ is trivial.
\end{proof}

\begin{corollary}\label{prop:global-types}
If a finite bi-Frobenius skew brace is bi-skew, two-sided,
$\lambda$-homomorphic or left nilpotent, then $\Fa=\Fm$.
\end{corollary}

\begin{proof}
For a bi-skew brace, apply \namedref{Theorem}{thm:containment} with
the operations reversed.

If $X$ is two-sided, so is its subbrace $\Fa$ by
\namedref{Lemma}{lem:strongleft}. Since $(\Fa,+)$ is nilpotent and
the maximum condition on subgroups holds by finiteness,
\cite[Theorem~4.27]{TrappTwo} gives the nilpotence of $(\Fa,\cdot)$.
If $F_{\cdot}\ne F_+$,
\namedref{Proposition}{prop:strict} would make $(F_+,\cdot)$ a Frobenius
group with trivial centre, a contradiction. Thus $F_{\cdot}=F_+$.

If $X$ is left nilpotent, then $X$ is trivial by \namedref{Theorem}{thm:left-nilpotent}.
Thus the two group operations coincide, and so do their Frobenius
kernels.

Suppose $X$ is $\lambda$-homomorphic and $\Fm<\Fa$.
By \namedref{Lemma}{lem:lambda-types}, $N=\ker\lambda$ is an ideal,
and $N$ and $X/N$ are trivial braces. If $\Fa\leq N$, then
$(\Fa,\cdot)=(\Fa,+)$ is nilpotent, contradicting
\namedref{Proposition}{prop:strict}. Thus $N<\Fa$ by
\namedref{Corollary}{prop:ideals}. Since $(N,\cdot)=(N,+)$
is nilpotent and normal in $(X,\cdot)$, we have
$N\leq\operatorname{Fit}(X,\cdot)=\Fm$. Hence $X/\Fm$ is a
quotient of the trivial brace $X/N$. This contradicts
\namedref{Proposition}{prop:strict}, since the two groups of $X/\Fm$
are not isomorphic.
\end{proof}
\begin{unnumberedremark}
Right nilpotency alone does not force $\Fm=\Fa$. For the groups in
\namedref{Example}{ex:42} with $p=7$, the construction in
\namedref{Proposition}{prop:cyclic-kernel-pairs} gives a brace of order
$42$ with $|\Fm|=7$ and $|\Fa|=21$. By
\namedref{Remark}{rem:right-nilpotent-construction}, $X^{(4)}=0$.

If $X$ is bi-skew, then $\Fm=\Fa=:F$ by
\namedref{Corollary}{prop:global-types}, and $X$ is right nilpotent
if and only if $\im\lambda$ is nilpotent \cite[Theorem~3.6]{StefTrapp}.
If $X$ is also right nilpotent, then $\lambda(F)$ and $\lambda(\Hm)$
commute because they have coprime orders in a nilpotent group. Hence
$\lambda(F)=\lambda([F,\Hm]_\cdot)=[\lambda(F),\lambda(\Hm)]=1$.
The next example shows that $F\leq\ker\lambda$ can fail for a right
nilpotent brace with common kernel if the bi-skew hypothesis is dropped.
\end{unnumberedremark}
\begin{example}\label{ex:lambda-not-biskew}
For odd primes $p,q$ with $q\mid p-1$, let $X$ be the brace
corresponding to $\widetilde K_0$ in the classification of Acri and
Bonatto \cite[Lemmas~3.25--3.26]{AB2}. Its two groups are nonisomorphic
Frobenius groups with elementary abelian kernels of order $p^2$.
Hence $\Fa=\Fm=:F$ by \namedref{Theorem}{thm:containment}.

In additive coordinates $(u,v,i)\in\mathbb F_p^2\times C_q$,
write $(u,v,i)+(r,s,j)=(u+a^ir,v+a^is,i+j)$, where
$a\in\mathbb F_p^\times$ has order $q$. Then $F=\mathbb F_p^2\times\{0\}$.
Here $N=\ker\lambda=\{(u,0,0):u\in\mathbb F_p\}$ is normal in
$(X,+)$ since $H_+$ acts by scalars on $F$.
The group $\lambda(X)$ is generated by the maps
$
S(u,v,i)=(u+v,v,i)\quad\text{and}\quad T(u,v,i)=(au,v,i)
$.
Both $S$ and $T$ preserve $N$, and so $N$ is
$\lambda$-invariant. Since $N=\ker\lambda$ is
also normal in $(X,\cdot)$, it is an ideal of $X$.
Since $TST^{-1}=S^a$ and $S$ has order $p$, we have
$[T,S]=S^{a-1}\ne1$. Thus $\lambda(X)$ is nonabelian.

Both $S$ and $T$ fix the last two coordinates, and so they induce
the identity on $(X,+)/N$. Hence $X^{(2)}=[(X,+),\lambda(X)]\leq N$.
The two laws therefore agree on $X/N$, giving
$\lambda_{x+y}=\lambda_{x\cdot y}=\lambda_x\lambda_y$.
Thus $X$ is $\lambda$-homomorphic but is not bi-skew by
\namedref{Lemma}{lem:lambda-types}. Since $N=\ker\lambda$,
we also have $X^{(3)}\leq N*X=0$.

Moreover,
$|\lambda(F)|=|F:N|=p$, and so $F\not\leq\ker\lambda$. A common fixed point of the two generators of $\lambda(X)$
satisfies
$v=0$ and $au=u$. This shows that the fixed set is the additive complement
$H=\{(0,0,i):i\in C_q\}$. Since $h\cdot k=h+\lambda_h(k)=h+k$
for $h,k\in H$, it is also a multiplicative complement.
Every brace automorphism $\psi$ preserves $H$, since
$\psi\lambda_x\psi^{-1}=\lambda_{\psi(x)}$. If $X$ were two-sided,
all multiplicative conjugations would be brace automorphisms
\cite[Proposition~2.3]{TrappTwo}. Hence $[F,H]_{\cdot}\leq F\cap H=\{0\}$, contrary to the
Frobenius action.\qed
\end{example}

\subsection{The star product on the multiplicative kernel}
The next lemma shows that the two operations on $\Fm$ coincide
when $(\Fm,+)$ is cyclic. Thus a cyclic additive Frobenius kernel
forces the multiplicative kernel to be cyclic, as used in
\namedref{Proposition}{prop:cyclic-kernel-pairs}.

When $|\Ha|$ is even, \namedref{Theorem}{thm:even-ring} gives an explicit
isomorphism from $(\Fm,\cdot)$ to $(\Fm,+)$ and shows that every triple product is zero, that is,
$(f*g)*h=0$ for all $f,g,h\in\Fm$.
\begin{lemma}\label{lem:cyclic-lambda-restriction}
Let $X$ be a finite bi-Frobenius skew brace. If $D$ is a cyclic
$\lambda$-invariant subgroup of $(X,+)$, then $\Fm*D=[D,\lambda(\Fm)]=0$.
\end{lemma}

\begin{proof}
Restriction gives a homomorphism $\rho\colon(X,\cdot)\to\Aut(D,+)$,
$x\mapsto\lambda_x|_D$. Since $D$ is cyclic, $\Aut(D,+)$ is abelian.
Thus $\rho(\Fm)=\rho([\Fm,\Hm]_\cdot)=[\rho(\Fm),\rho(\Hm)]=1$,
and so $\Fm*D=0$.
\end{proof}

\begin{theorem}\label{thm:even-ring}
Let $X$ be a finite bi-Frobenius skew brace with $|\Ha|$ even,
and put $F=\Fm$. Then $F$ has odd order, both groups on $F$ are
abelian, and $R=(F,+,*)$ is a commutative associative ring with
$R^3=0$. The map $\ell(f)=f-\frac12(f*f)$ is an isomorphism
from $(F,\cdot)$ to $(F,+)$. If $(F,+)$ is cyclic, then $F*F=0$.
\end{theorem}

\begin{proof}
By \namedref{Corollary}{cor:consequences}\hyperlink{part.cor-consequences.1}{(1)},
$|\Ha|$ divides $|\Hm|$, and so both complements have even order.
In each group the unique involution in the complement inverts the
kernel \cite[Theorem~6.3]{Isaacs}. Thus $(\Fa,+)$ and $(F,\cdot)$
are abelian of odd order. Since $F\leq\Fa$, both groups on $F$ are
abelian. Hence $F$ is a two-sided brace and $(F,+,*)$ is an
associative radical ring by \cite[p.~129]{Rump2006}.
It is commutative since $f*g=f\cdot g-f-g=g*f$.

Let $h$ be the involution in $\Hm$ and put $L=\lambda_h|_F$.
For $u,g\in F$, put $M_u(g)=u*g$ and $\mu_u=\lambda_u|_F=I+M_u$,
where $I$ is the identity on $F$. Since $h$ inverts $(F,\cdot)$
and $\lambda$ is a homomorphism, $L\mu_uL^{-1}=\mu_u^{-1}$.

Fix $f\in F$ and put $M=M_f$. Since $M_{-f}=-M$, adding the
identities for $u=f$ and $u=-f$ gives
$
  (I+M)^{-1}+(I-M)^{-1}=2I.
$
Multiplication by $I-M^2=(I+M)(I-M)$ gives $2I=2(I-M^2)$.
As $|F|$ is odd, $M_f^2=0$ for every $f\in F$. For $f,g\in F$,
we have $M_fM_g=M_gM_f=M_{f*g}$, and so
$0=M_{f+g}^2=(M_f+M_g)^2=2M_{f*g}$.
Thus $M_{f*g}=0$ for all $f,g\in F$, and $R^3=0$.

Write $u^2=u*u$. Since $f\cdot g=f+g+f*g$ and
$(f*g)*a=0$ for every $a\in F$, biadditivity and commutativity give
$
  (f\cdot g)^2=(f+g)*(f+g)=f^2+2(f*g)+g^2.
$ Thus
$\ell(f\cdot g)=\ell(f)+\ell(g)$, with inverse
$u\mapsto u+\frac12(u*u)$.

If $(F,+)$ is cyclic, \namedref{Lemma}{lem:cyclic-lambda-restriction}
applied to $D=F$ gives $F*F=0$.
\end{proof}

Let $h$ and $L$ be as in the proof, and put
$R_+=\ker(L-I)$ and $R_-=\ker(L+I)$.
Since $|R|$ is odd and $L^2=I$, coprime action gives
$(R,+)=C_R(L)\oplus[R,L]=R_+\oplus R_-$.
Indeed, $(L-I)R\subseteq R_-$ and $(L-I)R_-=2R_-=R_-$.
Both summands are $\lambda(\Hm)$-invariant since $h$ is central in $\Hm$.
If either summand is zero, then $L=\pm I$ centralizes
$\mu(F)=\{\mu_f:f\in F\}$. As $[F,h]_\cdot=F$, we obtain
$\mu(F)=[\mu(F),L]=1$, and so $F*F=0$.
Thus both summands are nonzero whenever $F*F\ne0$.

The ring $R$ determines the multiplicative law on $F$ through
$f\cdot g=f+g+f*g$. When both Frobenius complements have order $2$,
the pair $(R,L)$ determines the entire skew brace up to isomorphism,
as we show in \namedref{Section}{sec:involutory-complements}.

\subsection{Solvability of the additive and multiplicative groups}

\begin{proposition}\label{prop:solubility-direction}
For a finite bi-Frobenius skew brace,
$(X,+)$ solvable implies $(X,\cdot)$ solvable.
If the kernels are unequal, both groups are solvable. Consequently,
nonsolvability of either group forces common kernels.
If $X$ is bi-skew, two-sided or $\lambda$-homomorphic, then the two
groups are solvable simultaneously.
\end{proposition}

\begin{proof}
By \cite[Corollary~3.3]{ByottSolv}, a nonsolvable regular subgroup of
the holomorph of a finite solvable group has a section isomorphic to $\operatorname{GL}_3(2)$. Since the Frobenius kernel is nilpotent, every nonabelian simple
section $S$ of a finite Frobenius group is a quotient of a subgroup
$U$ of its complement. As $S$ is perfect, the stable term of the
derived series of $U$ still maps onto $S$. This term is itself a
perfect Frobenius complement, hence isomorphic to
$\operatorname{SL}_2(5)$ by Zassenhaus's theorem \cite[p.~181]{Isaacs}. Thus
$|S|\leq120$, which excludes $\operatorname{GL}_3(2)$ of order $168$. The regular embedding of
$(X,\cdot)$ in $\operatorname{Hol}(X,+)$ now proves the implication.

Suppose next that $\Fm<\Fa$.
If $|\Ha|$ is odd, the Frobenius complement $\Ha$ is solvable.
If it is even, \namedref{Proposition}{prop:strict} makes it cyclic.
Thus $(X,+)$ is solvable in either case, and the first implication
gives solvability of $(X,\cdot)$.

If $X$ is bi-skew, we can switch the two operations and apply the result again. If $X$ is two-sided, solvability of $(X,\cdot)$ implies solvability
of $(X,+)$ by \cite[Theorem~4.11]{TrappTwo}. In the $\lambda$-homomorphic case,
\namedref{Lemma}{lem:lambda-types} gives the ideal $N=\ker\lambda$ with
trivial kernel and quotient braces. Suppose that $(X,\cdot)$ is solvable. Then its normal subgroup
$(N,\cdot)$ and its quotient $(X/N,\cdot)$ are both solvable.
Since the two operations agree on $N$ and also on $X/N$,  $(N,+)$
and $(X/N,+)$ are solvable as well. Thus $(X,+)$ has a solvable
normal subgroup $(N,+)$ with solvable quotient, and hence $(X,+)$
is solvable.
\end{proof}

In the construction below, the additive complement is a group $G=AB$,
where $A$ and $B$ are subgroups of coprime orders and $B$ is cyclic.
The multiplicative complement is isomorphic to $A\times B$,
and $V$ is the common Frobenius kernel. \namedref{Example}{ex:mixed-solubility} shows
that $14520$ is the least order of a bi-Frobenius skew brace with
solvable multiplicative group and nonsolvable additive group.

\begin{proposition}\label{prop:factorization-extension}
Let $V$ be a nonzero finite-dimensional vector space over a finite field $k$,
and let $G\leq \mathrm{GL}(V)$. Assume that the action of $G$ on $V$
is Frobenius. Suppose that $G=AB$ for subgroups $A$ and $B$ of
coprime orders, with $B$ cyclic. Let $\chi\colon B\to k^\times$
be an injective homomorphism. For $v,w\in V$ and $g=ab,\ h\in G$ where $a\in A$ and $b\in B$, define
\[
\begin{aligned}
(v,g)+(w,h)     &= (v+g(w),gh),\\
(v,g)\cdot(w,h) &= (v+\chi(b)a(w),ahb).
\end{aligned}
\]
Then $X=(V\times G,+,\cdot)$ is a bi-Frobenius skew brace
with common Frobenius kernel $V\times\{1\}$. Its two groups are
$
(X,+)\cong (V,+)\rtimes G
\quad\text{and}\quad
(X,\cdot)\cong (V,+)\rtimes(A\times B),
$
where $(a,b)\in A\times B$ acts on $V$ by $w\mapsto\chi(b)a(w)$.
\end{proposition}

\begin{proof}
Let $g,h\in G$. Then $g$ is uniquely written in the form $g=ab$ with $a\in A$ and $b\in B$. Define
$g\circ h=ahb$, where the product on the right is taken in $G$.
Thus $g\circ h$ is the second coordinate of $(v,g)\cdot(w,h)$.
Writing $h=cd$ with $c\in A$ and $d\in B$, we obtain
$
g\circ h=acdb=(ac)(bd),
$
since $B$ is abelian. Hence $ab\mapsto(a,b)$ identifies
$(G,\circ)$ with $A\times B$. By \cite[Theorem~3.3, p.~56]{SV}, the original group law and
$\circ$ make $G$ a skew brace.

On $V$, both group laws are given by vector addition.
The additive law uses the Frobenius action of $G$ on $V$ given by
$\sigma(g)(w)=g(w)$. The multiplicative law uses the action of
$(G,\circ)\cong A\times B$ on $V$ given by
$\tau(g)(w)=\chi(b)a(w)$.  We have
$
  \sigma\bigl((g\circ h)g^{-1}\bigr)
  = aha^{-1}
  = \tau(g)\sigma(h)\tau(g)^{-1}.
$
Thus the compatibility condition of \cite[Proposition~2.1]{CGRV}
holds, and the stated operations on $V\times G$ define a skew brace.

By hypothesis, the additive group $(X,+)=V\rtimes_\sigma G$
is a Frobenius group with kernel $V\times\{1\}$. For the multiplicative group, suppose that $(a,b)\in A\times B$
fixes some $0\ne w\in V$. Then $\chi(b)a(w)=w$, and so
$a(w)=\chi(b)^{-1}w$. Writing $m=|a|$, we obtain
$
w=a^m(w)=\chi(b)^{-m}w.
$
Since $w\ne 0$, the order of $\chi(b)$ divides $m$.
It also divides $|B|$. As $m$ divides $|A|$ and
$\gcd(|A|,|B|)=1$, we obtain $\chi(b)=1$.
The injectivity of $\chi$ gives $b=1$. Now $a(w)=w$, and so $a=1$
by the Frobenius action of $G$ on $V$.
Thus the action of $A\times B$ on $V$ is Frobenius.
It follows that $(X,\cdot)\cong V\rtimes_\tau(A\times B)$
is a Frobenius group with the same kernel $V\times\{1\}$.\end{proof}

\begin{example}\label{ex:mixed-solubility}
By \cite[Example~4.1]{McCarron}, the smallest nonsolvable Frobenius
group has order $14520$, with kernel $V=(\mathbb F_{11}^{\,2},+)$
and complement $G\cong\operatorname{SL}_2(5)$. Conjugation embeds $G$
in $\mathrm{GL}(V)$. Since the action of $G$ on $V$ is Frobenius,
the orbit of each nonzero vector has size
$|G|=120=|V|-1$, and so $G$ acts regularly on $V\setminus\{0\}$.
Let $P$ be a Sylow $2$-subgroup of $G$. By \cite[p.~181]{Isaacs},
$A=N_G(P)\cong\operatorname{SL}_2(3)$. Choose a subgroup
$B=\langle b\rangle$ of order $5$. Since $A\cap B=1$ and
$|A||B|=24\cdot5=|G|$, we have $G=AB$.
The element $3$ has order $5$ in $\mathbb F_{11}^{\times}$, and so
$\chi(b)=3$ defines an injective homomorphism
$\chi\colon B\to\mathbb F_{11}^{\times}$.

\namedref{Proposition}{prop:factorization-extension} gives a
bi-Frobenius skew brace $X$ of order $11^2\cdot120=14520$
with common Frobenius kernel $V$ and
$(X,+)\cong V\rtimes\mathrm{SL}_2(5)$.
The central involution $z$ of $G$ acts as $-I$ on $V$, and so $[V,z]=V$.
Since $G$ is perfect, $(X,+)$ is perfect. In particular, $X$ is
nonsolvable as a skew brace. To compute the derived length of
$(X,\cdot)$, observe that $(A\times B)'=P\cong Q_8$ and
$P'=\langle z\rangle$. Since $[V,z]=V$, the successive derived
subgroups of $(X,\cdot)$ are
$
  V\rtimes P,\,\, V\rtimes\langle z\rangle,\,\, V,\,\,1.
$ Thus $(X,\cdot)$ is solvable of derived length $4$.
By \namedref{Proposition}{prop:solubility-direction}, this rules out
the bi-skew, two-sided and $\lambda$-homomorphic cases.\qed\end{example}

For minimality, a nonsolvable Frobenius group has a nonsolvable
complement $H$. As in the proof of \namedref{Proposition}{prop:solubility-direction},
the stable term of the derived series of $H$ is isomorphic to
$\operatorname{SL}_2(5)$. Hence $|H|\ge120$ and the kernel has order
at least $|H|+1$, giving the lower bound $120\cdot121=14520$.

\section{Cyclic additive Frobenius kernels}\label{sec:cyclic}

For each additive Frobenius group with cyclic kernel, we determine
the possible multiplicative groups and the number of isomorphism
classes for each pair. When the kernels coincide, we construct a representative of each
brace isomorphism class and determine its structural type.

\subsection{Possible multiplicative groups}

\begin{proposition}\label{prop:cyclic-kernel-pairs}
Let $A$ and $M$ be finite Frobenius groups of the same order, and
suppose that the kernel of $A$ is cyclic of order $n$. There exists
a skew brace with additive group $A$ and multiplicative group $M$
if and only if the kernel of $M$ is cyclic and its order divides $n$.
Every such brace satisfies $\Fm*\Fa=0$.
\end{proposition}

\begin{proof}
Suppose first that such a brace exists. By
\namedref{Theorem}{thm:containment}, $F_\cdot\leq F_+$.
Since $(F_+,+)$ is cyclic and $F_+$ is $\lambda$-invariant,
\namedref{Lemma}{lem:cyclic-lambda-restriction} gives $F_\cdot*F_+=0$.
Thus the two operations coincide on $F_\cdot$, and
$(F_\cdot,\cdot)$ is isomorphic to a subgroup of $(F_+,+)\cong C_n$.
Hence the multiplicative Frobenius kernel is cyclic of order dividing $n$.
Conversely, suppose that the kernel of $M$ is cyclic of order $b$
with $b\mid n$. Put $s=n/b$ and $m=|A|/n$. The kernel and complement
in each Frobenius group have coprime orders, and so $b,s,m$ are pairwise
coprime. Both complements are cyclic, since each acts faithfully
on a characteristic subgroup of prime order in the
corresponding kernel. With $U=C_b$, $D=C_s$ and $H=C_m$,
we may consequently write
$
 A=(U\times D)\rtimes H,\,\,\, M=U\rtimes(D\times H).
$
Write $\alpha_h$ and $\eta_h$ for the actions of $h\in H$ on $U$ and
$D$ in $A$, and $\beta_{d,h}$ for the action of $(d,h)\in D\times H$
on $U$ in $M$. On the common set $U\times D\times H$, the two group
laws for $x=(u,d,h)$ and $y=(v,e,k)$ are
\[
 x+y=(u+\alpha_h(v),\,d+\eta_h(e),\,h+k)\,\,\,\text{and}\,\,\,
 x\cdot y=(u+\beta_{d,h}(v),\,d+e,\,h+k).
\]
It follows that
$\lambda_x(y)=-x+(x\cdot y)
 =(\alpha_h^{-1}\beta_{d,h}(v),\,\eta_h^{-1}(e),\,k)$.
In particular, $\lambda_x(0,0,k)=(0,0,k)$ for every
$k\in H$, that is, $\lambda_x$ fixes $H$ pointwise.
Its restriction to the cyclic group $U\times D$ is an automorphism.
Since $\Aut(U\times D)$ is abelian, this restriction commutes with
the action of $H$.
Hence $\lambda_x\in\Aut(A)$ for every $x$, which gives the skew
brace identity.
\end{proof}

\begin{remark}\label{rem:right-nilpotent-construction}
For the brace just constructed, $\lambda(X)$ acts trivially on
$A/(U\times D)$, and so $X^{(2)}=[A,\lambda(X)]\leq U\times D$.
For $x=(u,d,0)$, we have $\lambda_x(v,e,k)=(\beta_{d,0}(v),e,k)$
since $\alpha_0=\id_U$ and $\eta_0=\id_D$.
Thus $\lambda(U\times D)$ acts trivially on $A/U$ and $\lambda(U)=1$.
Hence $X^{(3)}\leq U$ and $X^{(4)}=0$, and so $X$ is right nilpotent
even when $s>1$ and $\Fm=U<U\times D=\Fa$.

More generally, let $U$ be a nonzero finite abelian group with a
Frobenius action $\beta$ of $D\times H$. Take $\alpha_h=\beta_{0,h}$
for $h\in H$ and retain the Frobenius action of $H$ on $D$ when $D\ne0$.
Then $\alpha_h^{-1}\beta_{d,h}=\beta_{d,0}$ commutes with
every $\alpha_k=\beta_{0,k}$ because $D\times H$ is abelian.
Thus $\lambda_x$ still preserves addition, and the same argument
gives $X^{(4)}=0$ with $\Fa=U\times D$ and $\Fm=U$.
\end{remark}

\begin{remark}\label{rem:hopf-galois-cyclic-kernel}
Let $L/K$ be a finite Galois extension with Frobenius Galois group $M$,
and let $A$ be a Frobenius group of order $|M|$ with cyclic kernel
of order $n$. By \namedref{Remark}{rem:hopf-galois} and
\namedref{Proposition}{prop:cyclic-kernel-pairs}, $L/K$ admits a
Hopf--Galois structure of type $A$ if and only if the kernel of $M$
is cyclic of order dividing $n$.
\end{remark}

\subsection{Counting braces for a fixed pair of groups}
\label{subsec:cyclic-pair-count}

Let $n,m>1$ and suppose that the action of $C_m$
on $C_n$ is Frobenius.
Write both groups additively. The generator $1$ of
$C_m$ acts on $C_n$ by multiplication by some
$v\in(\Z/n\Z)^\times$. Since the action is faithful,
$v$ has order $m$.
For each prime $p$ dividing $n$, the action of $C_m$
on the unique subgroup of order $p$ in $C_n$ is faithful.
Thus $v$ has order $m$ modulo $p$, and so $m\mid p-1$ and $n$ is odd.
For $0<k<m$, no prime divisor of $n$ divides $v^k-1$,
and so $v^k-1$ is a unit modulo $n$.
Write $A(v)=C_n\rtimes C_m$ with addition
$(a,i)+(b,j)=(a+v^ib,i+j)$, and put $K=C_n\times\{0\}$.

Put $S_0=0$ and, for $i\geq1$, let $S_i=1+v+\dots+v^{i-1}=(v^i-1)/(v-1)$.
Thus $S_m=0$ and $S_i$ depends only on $i$ modulo $m$.
For $u\in(\Z/n\Z)^\times$ and $c\in\Z/n\Z$ define
$\varphi_{u,c}(a,i)=(ua+cS_i,i)$.

\begin{lemma}\label{lem:aut-metacyclic}
For fixed $n,m$, we have $A(v)\cong A(v')$ if and only if
$\gen{v}=\gen{v'}$ in $(\Z/n\Z)^\times$.
Moreover, $\Aut(A(v))=\{\varphi_{u,c}:u\in(\Z/n\Z)^\times,\ c\in\Z/n\Z\}$,
with $\varphi_{u,c}\varphi_{u',c'}=\varphi_{uu',\,uc'+c}$.
Every automorphism of $A(v)$ acts trivially on $A(v)/K$, and
$\varphi_{1,c}$ is conjugation by $((1-v)^{-1}c,0)\in K$.
\end{lemma}

\begin{proof}
By \cite[Lemma~2.8 and its proof]{DietrichLow}, an isomorphism
$A(v')\to A(v)$ inducing $i\mapsto ji$ on $C_m$ exists exactly
when $v'=v^j$, where $\gcd(j,m)=1$. This proves the first assertion.
For an automorphism of $A(v)$ we have $v=v^j$, and so
$j\equiv1\pmod m$ since $v$ has order $m$.

Thus every automorphism $\varphi$ acts trivially on $A(v)/K$,
and so $\varphi(0,1)=(c,1)$ for some $c\in\Z/n\Z$.
Since $K$ is characteristic, $\varphi(a,0)=(ua,0)$ for some
$u\in(\Z/n\Z)^\times$. Hence
$\varphi(a,i)=(ua,0)+i(c,1)=(ua+cS_i,i)$. Conversely, $\varphi_{u,0}$ is an automorphism
and $\varphi_{1,c}$ is conjugation by $((1-v)^{-1}c,0)$,
since $1-v^i=(1-v)S_i$. Thus $\varphi_{u,c}=\varphi_{1,c}\varphi_{u,0}$
is an automorphism. The composition rule follows directly.
\end{proof}

\begin{remark}\label{rem:cyclic-gamma}
Let $X$ be as in \namedref{Proposition}{prop:cyclic-kernel-pairs},
with $A=(X,+)$ and $M=(X,\cdot)$.
Since both complements are cyclic, the derived subgroups are $A'=(\Fa,+)$ and $M'=(\Fm,\cdot)$.
By \namedref{Lemma}{lem:aut-metacyclic}, $M$ acts trivially on $A/A'$,
and so $[A,M]\leq A'$ in $\Gamma_X=A\rtimes_\lambda M$.
Hence $\Gamma_X'=A'M'$. Since $\Fm*\Fa=0$, $M'$ centralizes $A'$,
and \namedref{Corollary}{cor:fitting-gamma} gives
$\Gamma_X'=A'\times M'=\operatorname{Fit}(\Gamma_X)$.
Thus $\Gamma_X$ is metabelian even when $\Fm<\Fa$, as in
\namedref{Example}{ex:42}. Its sections have Fitting height at most two,
and so none is $2$-Frobenius by \namedref{Lemma}{rem:two-frobenius}.
\end{remark}

\begin{theorem}[Count for a fixed pair of groups]\label{thm:cyclic-pair-count}
Let $A=A(v)$ be a Frobenius group with kernel $K=C_n\times\{0\}$
of order $n$ and complement of order $m$. Let $M$ be a Frobenius
group of the same order with cyclic kernel of order $b$ dividing $n$.
Put $s=n/b$ and
$\rad(s)=\prod_{p\mid s}p$, with $\rad(1)=1$.
The number of isomorphism classes of skew braces
with additive group $A$ and multiplicative group $M$ is
\[
              2^{\omega(n)}\varphi(m)\frac{s}{\rad(s)} .
\]
\end{theorem}

\begin{proof}
Put $\ell=sm$ and write $M=\gen{x}\rtimes\gen{h}$, where
$|x|=b$, $|h|=\ell$ and $hxh^{-1}=x^w$. Here $b,s,m$ are pairwise
coprime and $w$ has order $\ell$ modulo every prime dividing $b$.

By \namedref{Lemma}{lem:aut-metacyclic}, restriction to $K$ gives
$\sigma\colon\Aut(A)\to\Aut(K)$, where $\sigma(\varphi_{u,c})=u$.
Put $\tau=\varphi_{1,1}$. Then $\ker\sigma=\gen{\tau}$ and
$[\varphi_{u,c},\tau^a]=\tau^{(u-1)a}$.
Conjugation by $(a,i)$ induces $\varphi_{v^i,(1-v)a}$. Since
$Z(A)=1$ and $1-v$ is a unit, we identify $A$ with
$\operatorname{Inn}(A)=\sigma^{-1}(\gen{v})$ and write it multiplicatively.

By \cite[Theorem~A.5]{SV} and \cite[Propositions~3.2 and~3.4]{TsangHol},
we count pairs of homomorphisms $L,R\colon M\to\Aut(A)$ for which
$\delta(g)=R(g)L(g)^{-1}$ lies in $A$ and equals $1$ only for $g=1$.
Indeed, $\delta(gg')=\delta(g)L(g)(\delta(g'))$, since
$A$ is identified with $\operatorname{Inn}(A)$. The corresponding
action of $M$ on $A$ is $t\mapsto R(g)tL(g)^{-1}=\delta(g)L(g)(t)$.
The stabilizer of $1$ is trivial, and so the orbit map $\delta$
is bijective since $|M|=|A|$. The regular embedding is
$g\mapsto(\delta(g),L(g))$. Conjugation by $\Aut(A)$ acts
simultaneously on $L,R$, and changing the identification of $M$
with its image amounts to precomposing both maps by an automorphism of $M$.
By \namedref{Lemma}{lem:aut-metacyclic}, these automorphisms are given by
$x\mapsto x^a$ and $h\mapsto x^d h$, with $\gcd(a,b)=1$.

Since $[h,x]=x^{w-1}$ and $\gcd(w-1,b)=1$, we have $M'=\gen{x}$.
As $\Aut(K)$ is abelian, both $\sigma\circ L$ and $\sigma\circ R$
are trivial on $M'$. Their ratio $g\mapsto\sigma(R(g))/\sigma(L(g))$
is a homomorphism onto $\gen{v}$ since $\delta(M)=A$.
Thus $\sigma(\delta(h))=v^k$ for a unique $k\in(\Z/m\Z)^\times$.
Fix $k$. For each $p^e\parallel n$ (that is, $p^e\mid n$ but
$p^{e+1}\nmid n$), reduce both parameters of $\varphi_{u,c}$
modulo $p^e$. In $D_p=\Z/p^e\Z$ write $V=v^k$, $l=\sigma(L(h))$
and $r=\sigma(R(h))$. Then $r=Vl$ and $r-l$ is a unit.
Conjugation by $\varphi_{q,z}$ sends $\varphi_{u,c}$ to
$\varphi_{u,qc+(1-u)z}$.

If $p\mid b$, write $L(x)=\tau^a$ and $R(x)=\tau^c$ locally.
Before reduction, $L(x),R(x)\in\gen{\tau}$ commute, and so
$\delta(x^i)=\delta(x)^i$. Thus $\delta(x)$ has order $b$.
Its image $\tau^{c-a}$ has order $p^e$ since $p^e\parallel b$,
and so $c-a$ is a unit. Applying $L$ and $R$ to $[h,x]=x^{w-1}$
gives $(l-w)a=(r-w)c=0$. At least one of $a,c$ is a unit since
$c-a$ is a unit. If $a$ is a unit, then $l=w$ and $r-w$ is a unit,
forcing $c=0$. Similarly, if $c$ is a unit, then $r=w$ and $a=0$.
Suppose $a$ is a unit. Then $l=w$. We can conjugate so that
$L(x)=\tau$ and $R(h)=\varphi_{r,0}$. Indeed, if $r\not\equiv1\pmod p$,
use the conjugation formula above. Otherwise $R(h)$ belongs to the
$p$-group $\{\varphi_{u,c}:u\equiv1\pmod p\}$ and hence is trivial
since $p\nmid\ell$. If $L(h)=\varphi_{w,t}$, replacing $h$ by
$x^d h$ with $d\equiv-t\pmod{p^e}$ gives $L(h)=\varphi_{w,0}$
without changing $R(h)$.
The case where $c$ is a unit is symmetric.

If $p\mid s$, then $L(x)=R(x)=1$ locally since $p\nmid b$.
Before reduction, $\sigma(\delta(h))$ has order $m$, and so
$\delta^{-1}(\gen{\tau})=\gen{x,h^m}$. Hence the elements
$\delta(x^ih^{mj})$ run through $\gen{\tau}$ as $i,j$ vary.
As both $L(x)$ and $R(x)$ are trivial modulo $p^e$,
we have $\delta(x^ih^{mj})\equiv\delta(h^{mj})\pmod{p^e}$.
Hence, modulo $p$, each of the $p$ distinct powers of $\tau$
occurs as $\delta(h^{mj})$ for some integer $j$.
Over $\mathbb F_p$, every $\varphi_{u,c}$ with $u\ne1$ is conjugate
to $\varphi_{u,0}$ and has order dividing $p-1$.
If both $L(h)$ and $R(h)$ had order dividing $p-1$ modulo $p$,
then $\delta(h^{mj})$ would depend only on $j$ modulo $p-1$,
contrary to the occurrence of all $p$ values.
Thus exactly one reduces to a nonidentity power of $\tau$, since
$l\ne r$ modulo $p$. In $D_p$, conjugate by $\varphi_{1,z}$ to
make the second parameter of the other automorphism zero.
The remaining second parameter is still a unit, and so conjugation
by a suitable $\varphi_{q,0}$ makes it $1$.

The Chinese remainder theorem combines these conjugations and the
choices of $d$ into a single conjugation and a single change of $h$.
The possibilities at each prime are
\[
\begin{array}{c|cc|cc}
 &L(x)&R(x)&L(h)&R(h)\\ \hline
p\mid b &\tau&1 &\varphi_{w,0}&\varphi_{Vw,0}\\
        &1&\tau &\varphi_{V^{-1}w,0}&\varphi_{w,0}\\
p\mid s &1&1 &\varphi_{u,1}&\varphi_{Vu,0}\\
        &1&1 &\varphi_{V^{-1}u,0}&\varphi_{u,1}
\end{array}
\qquad (u\in 1+pD_p).
\]

For $p\mid s$, put $S_j(u)=1+u+\cdots+u^{j-1}$ for $j\geq1$
and $S_0(u)=0$. Then $\varphi_{u,1}^j=\varphi_{u^j,S_j(u)}$.
Since $p$ is odd, $S_p(z)\equiv p\pmod{p^2}$ for $z\equiv1\pmod p$
by the binomial theorem. Using integer representatives,
$S_j(u)\equiv j\pmod p$ and $S_{pj}(u)=S_j(u)S_p(u^j)$ show that
$p^e\mid S_j(u)$ exactly when $p^e\mid j$.
In particular, $S_\ell(u)=0$ in $D_p$, and so
$u^\ell=1+(u-1)S_\ell(u)=1$ and $\varphi_{u,1}^{\ell}=1$.

Choosing one row at each prime and combining the rows by the Chinese
remainder theorem therefore defines homomorphisms $L,R$ with $\delta(M)\subseteq A$.
If $\delta(x^ih^j)=1$, applying $\sigma$ gives $m\mid j$.
Comparing second parameters of $L(x^ih^j)$ and $R(x^ih^j)$ gives
$p^e\mid i$ for $p\mid b$ and $p^e\mid S_j(u)$ for $p\mid s$.
Hence $b\mid i$ and $s\mid j$, and so $\ell\mid j$.

Simultaneous conjugation and changes of generators
preserve $l$ and $r$ since $\Aut(K)$ is abelian and
$\sigma(L(x))=\sigma(R(x))=1$.
Since $v$ has order $m$ modulo $p$, the ratio
$r/l=v^k$ determines $k$.
For $p\mid b$, the two possible values $w$ and
$V^{-1}w$ of $l$ are distinct.
For $p\mid s$, exactly one of $l,r$ is congruent
to $1$ modulo $p$. Its position determines the row
and its value in $D_p$ determines $u$.
There are $\varphi(m)$ choices of $k$,
two rows at each $p\mid n$ and $p^{e-1}$ choices of $u$ at each
$p^e\parallel s$. Their product is $2^{\omega(n)}\varphi(m)s/\rad(s)$.
\end{proof}

\begin{corollary}\label{cor:cyclic-all-multiplicative}
Fix $A=A(v)$ as in \namedref{Theorem}{thm:cyclic-pair-count}.
Let $b>1$ divide $n$, put $s=n/b$, and
assume $\gcd(b,s)=1$. A multiplicative Frobenius group with kernel
of order $b$ occurs precisely when $sm\mid p-1$ for every $p\mid b$.
In that case the number of classes for this $A$ and $b$, allowing
all multiplicative groups, is
\[
      2^{\omega(n)}\varphi(m)\frac{s}{\rad(s)}
                    \varphi(sm)^{\omega(b)-1}.
\]
\end{corollary}

\begin{proof}
The kernel and complement must be cyclic by
\namedref{Proposition}{prop:cyclic-kernel-pairs}. Let $w$ be the unit
modulo $b$ by which a generator of the complement acts on the kernel.
The action is Frobenius exactly when $w$ has order $sm$ modulo each
prime $p\mid b$. Such a residue exists modulo $p$ exactly when
$sm\mid p-1$. For $p^e\parallel b$,
each of the $\varphi(sm)$ possible residues modulo $p$ lifts to a
unique solution of $w^{sm}=1$ modulo $p^e$, since $p\nmid sm$.
By \namedref{Lemma}{lem:aut-metacyclic}, two resulting groups are
isomorphic exactly when all local actions are raised to the same
unit power modulo $sm$. These simultaneous changes of generator
act freely. This gives
$\varphi(sm)^{\omega(b)-1}$ group types, and
\namedref{Theorem}{thm:cyclic-pair-count} counts the classes for each.
\end{proof}

For square-free order, $s=\rad(s)$ and \namedref{Theorem}{thm:cyclic-pair-count}
recovers \namedref{Proposition}{prop:squarefree-pairs}. For the pair
$C_{147}\rtimes_{-1} C_2$ and $C_{49}\rtimes_{19}C_6$ it gives four
classes, since $19^3\equiv-1\pmod{49}$ and $19$ has order six
modulo seven. A repeated prime in $s$ changes the count. Take
$A=C_{171}\rtimes_{-1}C_2$ and $M=C_{19}\rtimes_2 C_{18}$, both of
order $342$. Here $2$ has order $18$ modulo $19$, and $s=9$.
The three possible values of $u$ modulo $9$ are $1,4,7$, giving
$2^2(9/3)=12$ classes for this pair. The common kernel gives four
more classes, and $b=9$ fails the divisibility condition in
\namedref{Corollary}{cor:cyclic-all-multiplicative}. In all, there are
sixteen classes with this additive group.

\subsection{Classification for a common cyclic kernel}
We now assume that $\Fa=\Fm$. When $m=2$ and $n$ is odd, our count
agrees with \cite[Theorem~1.1]{KT}.
When the brace order is square-free, we construct a representative
of each common-kernel class counted in \cite[Theorem~2.2]{ABy}.

For a subset $S$ of the set $\pi(n)$ of prime divisors of $n$, let
$e_S\in\Z/n\Z$ be the idempotent congruent to $1$ modulo $p^{a}$ for
$p\in S$ and to $0$ modulo $p^{a}$ for $p\notin S$ (where
$p^{a}\parallel n$), and put $v_S=1-e_S+e_Sv\in(\Z/n\Z)^\times,$ the unit which agrees with $v$ modulo $p^{a}$ for $p\in S$ and with
$1$ for $p\notin S$. Thus $v_S^{\,j}=1-e_S+e_Sv^{j}$ and
$v_S-1=e_S(v-1)$. For the rest of this section, $s$ denotes a tuple $(s_p)_{p\mid n}$
of units modulo $m$. Let $v_s\in(\Z/n\Z)^\times$ be the unit
congruent to $v^{s_p}$ modulo $p^a$ for every $p^a\parallel n$.
Then $v_s$ satisfies the same hypotheses as $v$.

\begin{definition}\label{def:XSs}
For $S\subseteq\pi(n)$ and $s=(s_p)_{p\mid n}$ with
$s_p\in(\Z/m\Z)^\times$, let $X_{S,s}$ be the set $\Z/n\Z\times\Z/m\Z$
with the addition of $A(v)$ and the multiplication
\[
(a,i)\cdot(b,j)=\bigl(v_S^{\,j}a+(v_sv_S)^{i}b,\;i+j\bigr).
\]
\end{definition}

\begin{theorem}\label{thm:cyclic}
Fix the additive Frobenius group $A(v)=C_n\rtimes C_m$.
The models $X_{S,s}$ of \namedref{Definition}{def:XSs} represent each
isomorphism class of bi-Frobenius skew braces with additive group
$A(v)$ and common kernel $C_n$ exactly once.
The multiplicative group of $X_{S,s}$ is isomorphic to $A(v_s)$.

There are $(2\varphi(m))^{\omega(n)}$ classes. The additive and
multiplicative groups are isomorphic exactly when all the $s_p$
are equal. This occurs in $2^{\omega(n)}\varphi(m)$ classes.
\end{theorem}

\begin{proof}
\emph{The models.}
Put $u=v_S$. The bijection $(a,i)\mapsto(u^{-i}a,i)$ takes the
multiplication in \namedref{Definition}{def:XSs} to the group law of
$A(v_s)$, since
$
 u^{-(i+j)}\bigl(u^j a+(v_su)^i b\bigr)
   =u^{-i}a+v_s^i u^{-j}b.
$
The identity $u^j-1=(u-1)S_j$ gives
$\lambda_{(a,i)}
   =\varphi_{(v_su v^{-1})^i,\,v^{-i}(u-1)a}.
$
These maps are additive automorphisms by \namedref{Lemma}{lem:aut-metacyclic},
and so the brace identity holds. Both groups have Frobenius kernel
$K=C_n\times\{0\}$. The two operations coincide on $K$ and induce
the same addition on $X_{S,s}/K$. Since $u-1=e_S(v-1)$ and $v-1$
is a unit, the formula also gives $K\cap\ker\lambda=(1-e_S)K$.

\emph{Uniqueness and count.}
For each prime $p\mid n$, let $K_p$ be the Sylow $p$-subgroup of $K$.
The formula for $K\cap\ker\lambda$ shows that $p\in S$ exactly
when $K_p\cap\ker\lambda=0$.
On $K_p$, multiplicative conjugation by any lift of a generator
of $X/K$ is the $s_p$-th power of additive conjugation by the
same lift. The additive action has order $m$, and so this determines
$s_p$ modulo $m$. Both properties are preserved by brace
isomorphisms.

Each prime $p$ dividing $n$ allows two choices for membership in $S$
and $\varphi(m)$ choices for $s_p$. This gives
$(2\varphi(m))^{\omega(n)}$ classes. By \namedref{Corollary}{cor:cyclic-all-multiplicative}
with $b=n$, this is the total number of isomorphism classes with additive
group $A(v)$ and common kernel $K$. Hence every such brace occurs among
these models.

By \namedref{Lemma}{lem:aut-metacyclic}, $A(v_{s'})\cong A(v_s)$
if and only if $v_{s'}=v_s^k$ for some $k\in(\Z/m\Z)^\times$.
Since $v$ has order $m$ modulo each prime dividing $n$, this means
that $s'_p=ks_p$ for every $p\mid n$ with the same $k$.
Each multiplicative group type therefore corresponds to $\varphi(m)$
tuples, giving $\varphi(m)^{\omega(n)-1}$ types.
In particular, $A(v_s)\cong A(v)$ precisely for the constant tuples.
Each allows all $2^{\omega(n)}$ choices of $S$, giving
$2^{\omega(n)}\varphi(m)$ classes with isomorphic groups.
\end{proof}

\subsection{Solvability and supersolvability}

For the rest of this section, write $F=K$ for the common kernel of
$X_{S,s}$ and put $r=\omega(n),\allowbreak\; h=\varphi(m),\allowbreak\; u=v_S,\allowbreak\; w=v_su,\allowbreak\; \theta=wv^{-1}.$ Thus its multiplication is
$(a,i)\cdot(b,j)=(u^j a+w^i b,i+j)$.
The criteria and counts below refer to a fixed additive Frobenius
group $A(v)$ as in \namedref{Theorem}{thm:cyclic}.

\begin{corollary}\label{prop:cyclic-solubility}
Every $X_{S,s}$ is metatrivial, supersolvable and solvable of derived
length $2$. Both of its groups are nonabelian metabelian.
\end{corollary}

\begin{proof}
Both groups have cyclic complements and common abelian kernel $F$,
and so $(X,+)'=(X,\cdot)'=F$. Since $X/F$ and $F$ are trivial
abelian braces, $X$ is metatrivial and its derived ideal is $F$.
Thus $X$ and both its groups have derived length $2$ \cite{BBEJP}.
Every subgroup of the cyclic ideal $F$ is an ideal of $X$.
Refining $0<F$ and lifting a prime-factor subgroup series of the
trivial cyclic quotient gives supersolvability, as in \cite{BBEFPT}.
\end{proof}

\subsection{Lambda maps, bi-skew braces and two-sided braces}

Simpson and Truman~\cite{ST} determine which bicyclic braces are
bi-skew. For the models of \namedref{Theorem}{thm:cyclic} we
characterize bi-skewness, two-sidedness and $\lambda$-homomorphicity.

The lambda maps have the convenient form
\begin{equation}\label{eq:cyclic-type-lambda}
\lambda_{(a,i)}(b,j)
 =\bigl(\theta^i b+v^{-i}(u^j-1)a,j\bigr).
\end{equation}
Congruences involving the parameters $s_p$ are taken modulo $m$.

\begin{theorem}\label{thm:cyclic-types}
For $X=X_{S,s}$ the following statements hold.
\begin{enumerate}
\item \leavevmode\hypertarget{part.cyclic-types.1}{}$X$ is $\lambda$-homomorphic if and only if $S=\varnothing$.
This is also equivalent to each of the conditions
$F\leq\ker\lambda$, $\im\lambda$ abelian, and $\im\lambda$ cyclic.
There are $h^r$ such classes.
\item \leavevmode\hypertarget{part.cyclic-types.2}{}The following conditions are equivalent: $X\text{ is bi-skew};\allowbreak\; (u-1)(w-1)\equiv0\pmod n;\allowbreak\; s_p=-1\;\text{for every }p\in S.$ There are $(h+1)^r$ such classes.
\item \leavevmode\hypertarget{part.cyclic-types.3}{}The following conditions are equivalent: $X\text{ is two-sided};\allowbreak\; (w-v)(w-1)\equiv0\pmod n;\allowbreak\; s_p=-1\ (p\in S),\allowbreak\; s_p=1\ (p\notin S).$ There are $2^r$ such classes. Every one is bi-skew.
\item \leavevmode\hypertarget{part.cyclic-types.4}{}A brace in this family is both $\lambda$-homomorphic and two-sided
if and only if it is the trivial brace on $A(v)$.
\end{enumerate}
\end{theorem}

\begin{proof}
Put $\gamma=u-1$ and use the automorphisms
$\varphi_{c,d}$ and their composition rule from
\namedref{Lemma}{lem:aut-metacyclic}. \namedeqref{Formula}{eq:cyclic-type-lambda}
gives $\lambda_{(a,i)}=\varphi_{\theta^i,v^{-i}\gamma a}$.
Since $(X,\cdot)'=F$, we have $(\im\lambda)'=\lambda(F)$.
Thus $\im\lambda$ is abelian exactly when $F\leq\ker\lambda$,
or equivalently $S=\varnothing$, since $F\cap\ker\lambda=(1-e_S)F$.
In this case $\lambda$ factors through the common cyclic quotient
$X/F$, and so $X$ is $\lambda$-homomorphic and $\im\lambda$ is cyclic.

Conversely, if $X$ is $\lambda$-homomorphic, then
$X*X\leq\ker\lambda$ by \namedref{Lemma}{lem:lambda-types}.
Taking $(a,0)*(0,1)=(\gamma a,0)$ and using $\gamma=e_S(v-1)$,
with $v-1$ a unit, gives $e_SF\leq F\cap\ker\lambda=(1-e_S)F$.
Thus $S=\varnothing$. The $s_p$ can be chosen freely, giving
the $h^r$ classes in \hyperlink{part.cyclic-types.1}{(1)}.

Since $\lambda_{x+\lambda_x(y)}=\lambda_x\lambda_y$ and each
$\lambda_x$ is bijective, \namedref{Lemma}{lem:lambda-types} shows that
$X$ is bi-skew if and only if $\lambda_{x+y}=\lambda_y\lambda_x$
for all $x,y\in X$.

For $x=(a,i)$ and $y=(b,j)$, the first parameters of
$\lambda_{x+y}$ and $\lambda_y\lambda_x$ agree, and the difference
between their second parameters is $\gamma v^{-i}(v^{-j}-\theta^j)a$.
This vanishes for all $x,y$ if and only if $\gamma(v^{-1}-\theta)=0$,
or equivalently $(u-1)(w-1)\equiv0\pmod n$.

On a component outside $S$, $u=1$ and there is no condition. On a
component in $S$, $u=v$ and $u-1$ is a unit, and so the condition is
$w=v^{s_p+1}=1$, or $s_p=-1$. For each prime there are $h$ choices
outside $S$ and one inside, giving $(h+1)^r$. This proves \hyperlink{part.cyclic-types.2}{(2)}.

For two-sidedness, take $x=(a,i),y=(b,j),z=(c,k)$.
The difference between the first coordinates of
$(x+y)\cdot z$ and $x\cdot z-z+y\cdot z$ is $(w^i-v^i)(w^j-1)c.$ Thus two-sidedness is equivalent to $(w-v)(w-1)=0$.
Outside $S$, $w=v^{s_p}$ and $w-1$ is a unit, and so $w=v$ and
$s_p=1$. Inside $S$, $w-v=v(v^{s_p}-1)$ is a unit, and so $w=1$ and
$s_p=-1$. Each $S$ determines exactly one such tuple $s$, giving
$2^r$ classes. The criterion in \hyperlink{part.cyclic-types.2}{(2)} also holds. Finally, combining
\hyperlink{part.cyclic-types.1}{(1)} and \hyperlink{part.cyclic-types.3}{(3)} gives $S=\varnothing$ and all $s_p=1$, precisely the
trivial brace. This proves \hyperlink{part.cyclic-types.3}{(3)} and \hyperlink{part.cyclic-types.4}{(4)}.
\end{proof}

\begin{corollary}\label{cor:cyclic-biskew-isomorphic}
Exactly $2^r+h-1$ of the bi-skew classes have isomorphic additive
and multiplicative groups. If $m>2$, exactly two of the two-sided
classes have isomorphic groups, namely the trivial and almost
trivial braces. Thus $2^r-2$ two-sided classes have nonisomorphic
group structures when $m>2$. If $m=2$, all $2^r$ classes in the
whole family are two-sided and bi-skew.
\end{corollary}

\begin{proof}
By \namedref{Theorem}{thm:cyclic}, the groups are isomorphic exactly
when $s_p=c$ is constant. If $c=-1$, every $S$ is allowed
by the bi-skew criterion, giving $2^r$ choices. For each of the
other $h-1$ values of $c$, only $S=\varnothing$ is allowed.
For two-sidedness and $m>2$, the values $1$ and $-1$ are distinct,
and so constant $s$ forces $S$ to be empty or all of $\pi(n)$.
When $m=2$, the two values coincide and $h=1$.
\end{proof}

\subsection{Nilpotency and the class counts}

For $U\subseteq\pi(n)$, let $F_U$ be the subgroup of $F$ of
order $\prod_{p\in U}p^{v_p(n)}$, with $F_\varnothing=0$.
Put $T=S\cup\{p\mid n:s_p\not\equiv1\pmod m\}$.

\begin{corollary}\label{thm:cyclic-series}
The cyclic models satisfy $X^k=F_T$ for $k\geq2$ and
$X^{(k)}=F_S$ for $k\geq3$.
Thus $X$ is right nilpotent exactly when $S=\varnothing$,
or equivalently when $X$ is $\lambda$-homomorphic.
Only the trivial brace is left nilpotent or strongly nilpotent.
\end{corollary}

\begin{proof}
Put $A=(X,+)$. On $F$, the image of $\lambda$ is generated by
multiplication by $\theta$. Thus for $U\subseteq\pi(n)$,
$X*F_U=[F_U,\lambda(X)]=(\theta-1)F_U=F_{T\cap U}$,
since $\theta-1$ is a unit on the components in $T$ and zero elsewhere.
By \namedeqref{Formula}{eq:cyclic-type-lambda}, $\lambda(X)$ acts
trivially on $A/F_T$, and so $F_T=X*F\leq X*X\leq F_T$.

By \namedref{Lemma}{lem:aut-metacyclic}, $\lambda_{(a,0)}$ is
conjugation by $(-e_Sa,0)$, since $(1-v)^{-1}(u-1)=-e_S$.
Hence $F_U*X=[A,\lambda(F_U)]=[A,e_SF_U]_+=e_SF_U=F_{S\cap U}$,
where the penultimate equality follows from the Frobenius action.
As $S\subseteq T$, this proves both series formulas.
The condition $T=\varnothing$
means $S=\varnothing$ and all $s_p=1$, exactly the trivial brace.
Strong nilpotency implies left nilpotency, and the trivial brace
is strongly nilpotent.
\end{proof}
\begin{table}[htbp]
\centering
\scriptsize
\setlength{\tabcolsep}{3.5pt}
\setlength{\abovecaptionskip}{2pt}
\setlength{\belowcaptionskip}{0pt}
\renewcommand{\arraystretch}{1.0}
\caption{Class counts for skew braces with fixed additive group
$C_n\rtimes C_m$ and common Frobenius kernel $C_n$,
where $r=\omega(n)$ and $h=\varphi(m)$.}
\label{tab:cyclic-types}
\begin{tabular}{@{}lll@{}}
\toprule
Property & Parameter condition & Number\\
\midrule
All classes & Arbitrary $(S,s)$ & $(2h)^r$\\
Bi-skew & $s_p=-1$ on $S$ & $(h+1)^r$\\
Two-sided & $s_p=-1$ on $S$, $s_p=1$ outside $S$ & $2^r$\\
$\lambda$-homomorphic; right nilpotent & $S=\varnothing$ & $h^r$\\
Left or strongly nilpotent & $S=\varnothing$, all $s_p=1$ & $1$\\
\bottomrule
\end{tabular}
\end{table}
\FloatBarrier
\section{Bi-Frobenius skew braces of order \texorpdfstring{$p^nq$}{pⁿq}}
\label{sec:minimal}

Let $p\ne q$ be primes and put $d=\ord_q(p)$. A Frobenius kernel of
order $p^n$ admits a complement of order $q$ only if $d\mid n$.
We determine the possible kernel orders and then classify the braces for $n=d$,
when the kernel is elementary abelian and the complement acts irreducibly.

\subsection{Kernel orders and the left series}

\begin{theorem}\label{thm:prime-kernel-series}
A bi-Frobenius skew brace of order $p^nq$, with $n\geq1$, exists if
and only if $d\mid n$ or $p^n\mid q-1$. The two cases are mutually
exclusive. The Frobenius kernels coincide in a Hall ideal $F$,
characteristic in both groups.
\begin{enumerate}
\item If $d\mid n$, then $|F|=p^n$ and both complements have order
$q$. Put $m=n/d$, $F^1=F$ and $F^{i+1}=F*F^i$. Then
$|F^{i+1}|\leq p^{n-id}$ for $0\leq i\leq m$, and so $F^{m+1}=0$.
The group $\Gamma_F=(F,+)\rtimes_{\lambda^F}(F,\cdot)$ has
nilpotency class at most $m$.
\item If $p^n\mid q-1$, then $|F|=q$, both groups are isomorphic to
$C_q\rtimes C_{p^n}$ with faithful action, and there are
$2\varphi(p^n)$ brace isomorphism classes.
\end{enumerate}
\end{theorem}

\begin{proof}
A Frobenius kernel is a nontrivial proper Hall subgroup. If its order
is $p^n$, counting the orbits of the complement gives $q\mid p^n-1$,
equivalently $d\mid n$. If its order is $q$, the complement embeds in
$\Aut(C_q)\cong C_{q-1}$, and so $p^n\mid q-1$. These conditions force
opposite inequalities between $p^n$ and $q$. Thus the two kernels have
the same order, and \namedref{Theorem}{thm:containment} gives the
common characteristic Hall ideal. For $d\mid n$, a scalar of order $q$
on $\bF_{p^d}^{\,n/d}$ gives a Frobenius group and hence a trivial
brace. For $p^n\mid q-1$, the unique subgroup of order $p^n$ in
$\Aut(C_q)$ gives the stated group, and
\namedref{Theorem}{thm:cyclic} gives the count.

Suppose $|F|=p^n$. In $\Gamma_X$ put $T=\Gamma_F=D\rtimes M$, with
$D=F\times\{0\}$ and $M=\{0\}\times F$. Write $D_1=D$ and
$D_{i+1}=[D_i,T]$. Both $T=\ker(\Gamma_X\to\Gamma_{X/F})$ and
$D=T\cap((X,+)\times\{0\})$ are normal in $\Gamma_X$, as is every
$D_i$. Since $D_i\leq\gamma_i(T)$ and $T$ is a $p$-group, the series
reaches $1$. Equality at any step would make the series constant
thereafter. Thus the nontrivial terms decrease strictly.
By coprime fixed-point lifting, the action of $\Ha\times\{0\}$ on
each nontrivial factor $D_i/D_{i+1}$ is Frobenius.
If $|D_i/D_{i+1}|=p^a>1$, then $q\mid p^a-1$ and hence
$d\mid a$. Thus $|D_{i+1}|\leq p^{n-id}$ for $0\leq i\leq m$.
The identity $F^{i+1}\times\{0\}=[M,F^i\times\{0\}]$ in $T$
gives $F^i\times\{0\}\leq D_i$ by induction
(cf.~\cite[(4.1)]{CSV}).

Applying the same orbit count to $\Hm$ on the lower central factors
of $M\cong(F,\cdot)$ gives $\gamma_{m+1}(M)=1$.
By \cite[(1.30) and Proposition~1.33]{DarneSuciu} applied to
$T=D\rtimes M$, we have $\gamma_i(T)=D_i\rtimes\gamma_i(M)$.
Since $D_{m+1}=1=\gamma_{m+1}(M)$, we obtain $\gamma_{m+1}(T)=1$.
\end{proof}

\begin{example}\label{ex:prime-kernel-series-sharp}
Both bounds in \namedref{Theorem}{thm:prime-kernel-series} are attained
for every $1\le m<q$. Let $E=\bF_{p^d}$, choose $\zeta\in E^\times$
of order $q$, and take $R=(t)$ in $E[t]/(t^{m+1})$, with
$u\circ v=u+v+uv$. On $R\times C_q$ take the additive group
$(R,+)\rtimes_\alpha C_q$ and the multiplicative group
$(R,\circ)\rtimes_\beta C_q$, where a generator acts by
$\alpha(u)=\zeta u$ and $\beta(u(t))=u(\zeta t)$, respectively.
The substitution defining $\beta$ is a ring automorphism. Both
$\beta$ and the maps $v\mapsto v+uv$ are $E$-linear and hence
commute with $\alpha$. Thus Bourn's criterion
\cite[arXiv version, Theorem~3.5]{BournSplit} applies.
The two actions of $C_q$ are Frobenius,
since $\alpha$ acts as $\zeta$ on $R$ and $\beta$ as $\zeta^j$
on $Et^j$ for $1\le j\le m<q$.

Identifying the common kernel $F$ with $R$, we have $F^j=(t^j)$,
and so $|F^{i+1}|=p^{d(m-i)}$ for $0\le i\le m$. As
$F^m\times\{0\}\le\gamma_m(\Gamma_F)$ is nontrivial, the class is exactly $m$.
For $(p,q,m)=(2,3,2)$ this gives order $48$, $|F*F|=4$ and
$(F,+)\cong C_2^4$. Since $(at+bt^2)^{\circ 2}=a^2t^2$,
$(F,\circ)$ has exponent $4$ and exactly four elements of square $0$,
and so $(F,\circ)\cong C_4^2$.\qed
\end{example}

\subsection{Abelian kernels with zero star product}

Let $V$ be a nonzero finite abelian $p$-group, let $q\ne p$ be prime,
and write $I$ for the identity on $V$.

\begin{theorem}\label{thm:prime-trivial-kernel}
Bi-Frobenius skew braces with common kernel $(F,+)=V$, complements
of order $q$, and $F*F=0$ are parametrized by quadruples $(A,B,C,D)$.
Here $A$ and $B$ are fixed-point-free automorphisms of $V$,
each of order $q$. The automorphism $C$ of $V$ satisfies $C^q=I$,
and $D\in\operatorname{End}(V)$ satisfies
\begin{equation}\label{eq:prime-trivial-intertwining}
 AC=CA,\qquad DB=CD,\qquad (I+D)B=AC(I+D).
\end{equation}
Each $Q_i=I+D-A^iD$ is invertible, and the two laws on $V\times\Z/q\Z$ are
\[
\begin{aligned}
 (v,i)+(w,j)&=(v+A^i w,i+j),\\
 (Q_i v,i)\cdot(Q_j w,j)&=(Q_{i+j}(v+B^i w),i+j).
\end{aligned}
\]
Two quadruples give isomorphic braces exactly when conjugation by some
$T\in\Aut(V)$ sends $(A,B,C,D)$ to $((A')^e,(B')^e,(C')^e,D')$
for some $e\in\bF_q^\times$. Moreover,
$F\cap\ker\lambda=\ker D$.
\end{theorem}

\begin{proof}
Realize the additive group $G=V\rtimes\langle A\rangle$ as the maps
$\tau_v A^i$ on $V$, where $\tau_v(w)=v+w$. Each automorphism of $G$
is conjugation by a unique affine map $\tau_w S$. Indeed, it restricts to
$S$ on the characteristic subgroup $V$ and sends $A$ to $\tau_z A^e$,
with $SAS^{-1}=A^e$ and $w=(I-A^e)^{-1}z$.

Let $r_x$ induce $\lambda_x$ by conjugation and set $l_x=xr_x$.
By uniqueness, $r_{x\cdot y}=r_xr_y$, and then
$x\cdot y=xr_xy r_x^{-1}$ gives $l_{x\cdot y}=l_xl_y$.
For $f\in F$, the two laws agree on $F$ and $\lambda_f|_F=I$.
Thus $r_f=\tau_{Df}$ and $l_f=\tau_{(I+D)f}$ for an endomorphism $D$,
whence $F\cap\ker\lambda=\ker D$.

The quotient brace $X/F$ is trivial, since its order $q$ is
coprime to $|\Aut(C_q)|=q-1$. Choose a generator $h$ of a
multiplicative complement whose image in $G/V$ is $AV$.
The pair $(l_h,r_h)$ fixes a point $(a,b)\in V^2$, since its order
divides $q$ and $q\nmid |V|^2$. Replacing $h$ by $f\cdot h\cdot f^{-1}$
with $f=b-a$ moves the fixed point to $(a+(I+D)f,b+Df)$.
Its coordinates agree. Taking their common value as origin makes
$l_h,r_h$ linear. Thus $h=l_hr_h^{-1}=A$. Write $r_h=C$. Then
$l_h=AC$ and $C^q=I$. Conjugation by $C$ fixes $A$ modulo $V$,
since $X/F$ is trivial. Hence $[C,A]\in V\cap\Aut(V)=\{I\}$
in the affine group, and $AC=CA$.
Let $B$ be conjugation by $h$ on $(F,\cdot)=(V,+)$.
Conjugating $(l_f,r_f)$ by $(AC,C)$ gives
\eqref{eq:prime-trivial-intertwining}. For $x=f\cdot h^{\cdot i}$,
\[
 x=l_xr_x^{-1}
   =\tau_{(I+D)f}(AC)^i(\tau_{Df}C^i)^{-1}
   =\tau_{Q_i f}A^i.
\]
This gives the asserted group laws. The automorphisms $A$ and $B$
determine the additive and multiplicative Frobenius actions, respectively.

Conversely, \eqref{eq:prime-trivial-intertwining} implies
$Q_{i+j}B^i=(AC)^i Q_j$. Taking $j=0$ shows that $Q_i$ is invertible,
and so the displayed multiplicative law gives a group isomorphic to
$V\rtimes_B C_q$. For $x=(Q_i v,i)$ the same identity gives
$\lambda_x(w,j)=(C^i w+(I-A^j)Dv,j)$, conjugation by $\tau_{Dv}C^i$
on $G$. Thus the brace identity holds, both groups are Frobenius,
and $Q_0=I$ gives $F*F=0$.

A brace isomorphism restricts to some $T\in\Aut(V)$ and induces a
common power $e$ on the quotient. Conjugation on the abelian kernel
therefore gives the identities for $A,B$, and $\lambda_h|_F=C$,
$\lambda_f|_F=I$ give the one for $C$. The unique translation inducing
$\lambda_f$ is carried to that inducing $\lambda'_{Tf}$, and so $TD=D'T$.
Conversely the four identities give $TQ_i=Q'_{ei}T$, and
$(v,i)\mapsto(Tv,ei)$ preserves both laws.
\end{proof}

\begin{corollary}\label{cor:prime-multiplicity-free}
If the additive complement of prime order $q$ acts on an elementary
abelian common kernel $F$ with pairwise nonisomorphic irreducible
constituents, then $F*F=0$. Hence
\namedref{Theorem}{thm:prime-trivial-kernel} applies to every such brace.
\end{corollary}

\begin{proof}
Let $A$ be the automorphism of $F$ induced by a generator of $\Ha$.
As $X/F$ has prime order, every $\lambda_x$ fixes $X/F$ pointwise.
Lifts of the same element act identically by additive conjugation on
the abelian kernel $F$. Thus $\lambda_x|_F$ centralizes $A$. By the multiplicity assumption,
this centralizer is a product of multiplicative groups of finite fields
of characteristic $p$, and so its $p$-subgroup $\lambda(F)|_F$ is trivial.
\end{proof}

For an intermediate $F\cap\ker\lambda$, take $V=E^2$, where
$E=\bF_{p^d}$ contains $\zeta$ of order $q$. With $A=B=\zeta I$,
$C(u,v)=(u,\zeta v)$ and $D(u,v)=(0,-v)$,
\eqref{eq:prime-trivial-intertwining} holds and
$F\cap\ker\lambda=E\oplus0$ in a brace of order $p^{2d}q$.

When $F\leq\ker\lambda$ we have $D=0$, $Q_i=I$ and $C=A^{-1}B$.
Thus the two laws are the semidirect products defined by $A$ and $B$.
Every commuting pair of fixed-point-free automorphisms $A,B$
of order $q$ occurs, up to simultaneous conjugation and a common
nonzero power.

\begin{corollary}\label{cor:prime-matrix-count}
Let $F\cong C_p^n$, $d=\ord_q(p)$ and $s=(q-1)/d$.
Bi-Frobenius skew braces with common kernel $F\leq\ker\lambda$ and
complements of order $q$ exist exactly when $d\mid n$. For $n=md$,
their number up to isomorphism is
\[
 \frac{1}{s}\sum_{\ell\mid\gcd(m,s)}
 \varphi(\ell)\binom{(m+s(q-1))/\ell-1}{m/\ell}.
\]
\end{corollary}

\begin{proof}
Over $E=\bF_{p^d}$ the commuting automorphisms $A$ and $B$ are
simultaneously diagonalizable, with joint eigenvalues $(\zeta^a,\zeta^b)$ for
$a,b\in\bF_q^\times$ and $\zeta$ of order $q$. Each Frobenius
orbit of $(a,b)$ has length $d$ and gives one irreducible module over
$\bF_p$, realized on $E$ by multiplication by $\zeta^a,\zeta^b$.
Thus $d\mid n$, and simultaneous conjugacy classes correspond to all
arrays of orbit multiplicities of sum $m=n/d$.

The orbit labels are $(a\langle p\rangle,b/a)$ in
$H\times\bF_q^\times$, where $H=\bF_q^\times/\langle p\rangle$.
A common power multiplies the first index by its class in $H$. An element
of order $\ell$ permutes the $s(q-1)$ positions in cycles of length
$\ell$. A fixed array is constant on each cycle, and so it exists only if
$\ell\mid m$ and is then a weak composition of $m/\ell$ into
$s(q-1)/\ell$ parts. Burnside's lemma gives the stated sum.
\end{proof}

\subsection{Classification in order \texorpdfstring{$p^dq$}{pᵈq}}

When $n=d$, \namedref{Theorem}{thm:prime-kernel-series} gives $F*F=0$.
As we show below, the multiplicative complement acts irreducibly on $F$.
Thus its invariant subgroup $F\cap\ker\lambda$ is either $0$ or $F$. Already for $n=2d$
the bound gives $F^3=0$ and $|F^2|\leq p^d$. Two braces of order $48$
illustrate what changes. Here $p=2$, $q=3$ and $d=2$.
In \namedref{Example}{ex:prime-kernel-series-sharp} we have $|F^2|=4$.
In the example with $D(u,v)=(0,-v)$ on
$F=\bF_4\oplus\bF_4$, we have $F^2=0$ but
$F\cap\ker\lambda=\ker D=\bF_4\oplus0$.
\namedref{Theorem}{thm:prime-trivial-kernel} includes the latter brace.
A classification for arbitrary $n$ must also determine which nonzero
kernel products are compatible with the two complement actions.

Let $c_p(g)=g^{-1}\sum_{j=0}^{g-1}(p^{\gcd(g,j)}-2)$, the number of
Frobenius orbits on $\bF_{p^g}^{\times}\setminus\{1\}$.

\begin{theorem}\label{thm:minimal-order}
Let $p\ne q$ be primes, $d=\ord_q(p)$ and $K=\bF_{p^d}$. Let
$G=(K,+)\rtimes\gen{t}$, where $|t|=q$ and $tvt^{-1}=\zeta v$ for a fixed $\zeta\in K^\times$ of order $q$.
Every bi-Frobenius skew brace of order $p^dq$ has common kernel
$F\cong C_p^d$, satisfies $F*F=0$, and has both groups isomorphic
to $G$. Its isomorphism class belongs to exactly one of the following cases.
\begin{enumerate}
\item[(i)] \hypertarget{part.minimal-order.i}{}$F\leq\ker\lambda$.
There is one class $Y_c$ for each $c\in\bF_q^\times$.
On $K\times\Z/q\Z$ its two operations are
\[
 (v,i)+(w,j)=(v+\zeta^i w,i+j),\qquad
 (v,i)\cdot(w,j)=(v+\zeta^{ci}w,i+j).
\]
\item[(ii)] \hypertarget{part.minimal-order.ii}{}$\ker\lambda=0$.
Write the law of $G$ multiplicatively. For each fixed-point-free
endomorphism $\varepsilon$ below, put $\delta(g)=\varepsilon(g)g^{-1}$.
The additive law is that of $G$, and the multiplicative law is
$\delta(g)\cdot\delta(h)=\delta(gh)$.
\begin{enumerate}
\item[(a)] \hypertarget{part.minimal-order.a}{}$\varepsilon|_K=0$
and $\varepsilon(t)=t^r$, with one class for each
$r\in\bF_q\setminus\{1\}$.
\item[(b)] \hypertarget{part.minimal-order.b}{}$\varepsilon(v)=av^{p^k}$
and $\varepsilon(t)=t^{p^k}$, where $1\le k<d$, $a\in K^\times$ and
$N_{K/E_k}(a)\ne1$ for $E_k=\bF_{p^{\gcd(d,k)}}$.
Two such maps give the same class exactly when $k$ agrees and
their norms lie in the same Frobenius orbit.
\end{enumerate}
\end{enumerate}
The total number of classes is
$M_{p,q}=2(q-1)+\sum_{k=1}^{d-1}c_p(\gcd(d,k))$.
\end{theorem}

\begin{proof}
By \namedref{Theorem}{thm:prime-kernel-series}, $|F|=p^d$ and $F*F=0$.
By coprime fixed-point lifting, the induced action of the complement
on $F/\Phi(F)$ is Frobenius. Each irreducible constituent is therefore
nontrivial and has dimension $d$. Since $|F|=p^d$, we have $\Phi(F)=1$
and the action is irreducible. This applies to both groups and
identifies each with $G$ after a choice of complement generator.

Use the notation of \namedref{Theorem}{thm:prime-trivial-kernel} and
take $A(v)=\zeta v$. As $\ker D$ is $B$-invariant, irreducibility
gives $D=0$ or $D$ invertible. If $D=0$, the multiplicity array in
the proof of \namedref{Corollary}{cor:prime-matrix-count} has just one
nonzero entry, since $m=1$. Its row can be chosen to be $\gen{p}$,
and its column $c$ gives the two Frobenius actions in \hyperlink{part.minimal-order.i}{(i)}, in which
the chosen generator acts by multiplication by $\zeta$ and $\zeta^c$,
respectively.

Suppose $D$ is invertible. Then $C=DBD^{-1}$ has order $q$ and commutes with $A$. Hence $C=A^s$
for some $s\ne0$, since $C_{\GL(d,p)}(A)=K^\times$.
In the pair $(l_x,r_x)$ of the proof of
\namedref{Theorem}{thm:prime-trivial-kernel}, the maps $r_f$ run through
all translations and $r_h=C$ generates $\gen{A}$. Thus $x\mapsto r_x$
identifies $(X,\cdot)$ with $G$, and $\lambda_x$ is conjugation by
$r_x$. In particular $\ker\lambda=0$. Since $l_x=xr_x$, the maps $l_x$ also belong
to $G$, and so $\varepsilon(r_x)=l_x$ defines an endomorphism of $G$.
The identity $x=l_xr_x^{-1}$ gives $x=\delta(r_x)$ and makes
$\varepsilon$ fixed-point-free.

Conversely, a fixed-point-free endomorphism $\varepsilon$ gives
a regular action $y\mapsto\varepsilon(g)y g^{-1}$ and the stated
brace law \cite[Propositions~1 and~2]{BC}. For $x=\delta(g)$,
we have $\lambda_x(y)=gyg^{-1}$, and hence
$\im\lambda=\operatorname{Inn}(G)$. Since $Z(G)=1$, each permutation
determines the pair $(\varepsilon(g),g)$ uniquely. Conjugating the
regular subgroup by $\psi\in\Aut(G)$ replaces $\varepsilon$ by
$\psi\varepsilon\psi^{-1}$. This proves the conjugacy criterion.
Returning to the common origin chosen in the proof of
\namedref{Theorem}{thm:prime-trivial-kernel}, we have
$r_h=A^s$ and $l_h=A^{1+s}$. Thus $\varepsilon(t)=t^r$
with $r=1+s^{-1}\ne1$.
Since $K=[K,t]=G'$, every endomorphism of $G$ preserves $K$.
Thus $U=\varepsilon|_K$ satisfies $UA=A^rU$. Irreducibility gives
$U=0$ or $U$ invertible. The first case gives \hyperlink{part.minimal-order.a}{(a)}, and conjugacy
preserves $r$ on $G/K$.

If $U$ is invertible it normalizes $\gen{A}$, whose normalizer is
$\Gamma\mathrm L(1,K)$ \cite[arXiv version, Section~3]{WangFrob}. Thus $U(v)=av^{p^k}$ and
$r=p^k\pmod q$, uniquely determining $1\le k<d$. As $r\ne1$,
all fixed points lie in $K$. Since $K^\times$ is cyclic, the elements
$b^{1-p^k}$ with $b\in K^\times$ form the kernel of $N_{K/E_k}$.
Hence $U$ fixes a nonzero vector exactly when $N_{K/E_k}(a)=1$.
Conjugation by $v\mapsto bv^{p^j}$ replaces $a$ by
$a^{p^j}b^{1-p^k}$, and every such map extends to $G$ by
$t\mapsto t^{p^j}$. This proves \hyperlink{part.minimal-order.b}{(b)} and gives $c_p(\gcd(d,k))$
classes for this $k$. Adding the $q-1$ classes from each of \hyperlink{part.minimal-order.i}{(i)} and
\hyperlink{part.minimal-order.a}{(a)} gives the formula.
\end{proof}

Grouping by $g=\gcd(d,k)$ gives
$M_{p,q}=2(q-1)+\sum_{g\mid d,\,g<d}\varphi(d/g)c_p(g)$.
For prime $d$ this is $2(q-1)+(d-1)(p-2)$.

\begin{corollary}\label{cor:minimal-types}
Among the $M_{p,q}$ classes, exactly $q$ are bi-skew.
The only two-sided braces are the trivial and almost trivial braces,
and the latter is the only bi-skew class with $\ker\lambda=0$.
The $\lambda$-homomorphic classes are exactly the $q-1$ right
nilpotent classes. Only the trivial brace is left nilpotent.
All classes are metatrivial and solvable of derived length $2$,
and are supersolvable exactly when $d=1$.
\end{corollary}

\begin{proof}
For $Y_c$ we have
$\lambda_{(v,i)}(w,j)=(\zeta^{(c-1)i}w,j)$.
Thus $\lambda$ is a homomorphism on both groups with cyclic image,
giving bi-skewness and $Y_c^{(3)}=0$ by
\namedref{Lemma}{lem:lambda-types}. Right distributivity for the sum
$(0,1)+(0,1)$ multiplied by $(1,0)$ requires
$(\zeta^c-1)(\zeta^c-\zeta)=0$, hence $c=1$.

In case \hyperlink{part.minimal-order.ii}{(ii)}, let $\beta_x(y)=x\cdot y\cdot x^{-1}$. Since
$\lambda_{\beta_x(y)}=\lambda_x\lambda_y\lambda_x^{-1}$ and
$\lambda$ is injective, \namedref{Lemma}{lem:lambda-types} gives
bi-skewness exactly when $\lambda_x=\beta_x$ for every $x$.
Writing $z=\beta_x(y)$, we then obtain
$z\cdot x=x\cdot y=x+\lambda_x(y)=x+z$.
Thus the brace is almost trivial. Conversely, the almost trivial
brace, given by $\varepsilon=0$, is both bi-skew and two-sided.

If the brace is two-sided, then $\beta_x$ is a brace automorphism
\cite[Proposition~2.3]{TrappTwo}. Hence
\[
\beta_x\lambda_y\beta_x^{-1}=\lambda_{\beta_x(y)}
=\lambda_x\lambda_y\lambda_x^{-1}.
\]
Thus $\lambda_x^{-1}\beta_x$ centralizes
$\im\lambda=\operatorname{Inn}(G)$. Since $Z(G)=1$, this forces
$\beta_x=\lambda_x$, and the preceding argument applies.

Right nilpotency forces a nonzero lambda kernel by the last nonzero
term of the right series, and $\lambda$-homomorphic braces are right
nilpotent by \namedref{Lemma}{lem:lambda-types}. The left nilpotency
claim follows from \namedref{Theorem}{thm:left-nilpotent}.
The series $0<F<X$ has trivial abelian factors and $(X,+)$ is
nonabelian, giving the derived length. For $d>1$ an ideal of prime
order would lie in $F$ by \namedref{Corollary}{prop:ideals},
contrary to irreducibility. For $d=1$ apply
\namedref{Corollary}{prop:cyclic-solubility}.
\end{proof}

For $d=1$ the formula gives $2(q-1)$, in agreement with \cite{AB1}.
For $d=2$ it gives $p+2q-4$, the type~10 entry of
\cite[Theorem~1.7(ii)]{CCD} for odd $p$. In particular,
$M_{2,5}=9$, $M_{3,13}=26$, and $M_{3,5}=14$, for orders
$80$, $351$, and $405$, respectively.

\section{Bi-Frobenius skew braces with involutory complements}
\label{sec:involutory-complements}

Throughout this section, both Frobenius complements have order $2$.
For an abelian group $T$, write $\operatorname{Dih}(T)=T\rtimes C_2$,
with the involution acting by inversion. Division by $2$ in an abelian
group of odd order means the inverse of its doubling automorphism.
Rings are not assumed to have an identity.

\subsection{Construction and classification}

\begin{theorem}[The kernel and the two group structures]
\label{thm:inv-structure}
Let $X$ be a finite bi-Frobenius skew brace with
$|H_+|=|H_\cdot|=2$. Then $F_+=F_\cdot=F$ is an ideal of odd order,
abelian under both operations. Moreover, $R=(F,+,*)$ is a commutative
associative ring with $R^3=0$.

Let $h$ be the nonidentity element of a multiplicative complement, and put
$M_f(g)=f*g$, $\mu_f=I+M_f=\lambda_f|_F$ and $L=\lambda_h|_F$. Then
$L^2=I,\,\, L\mu_fL=\mu_f^{-1},\,\, LM_fL=-M_f.
$
Also $\lambda_h(h)=h$ and $\lambda_f(h)=D(f)+h$, where $D(f)=-L(f^{-1})-f=L(f)-L(f*f)-f.$ The map $\ell(f)=f-\frac12(f*f)$ is an isomorphism from the
multiplicative group of $F$ to its additive group. Thus, writing $T$
for the additive group of $F$, we have $(X,+)\cong(X,\cdot)\cong\operatorname{Dih}(T).$ \end{theorem}

\begin{proof}
The kernels coincide by \namedref{Corollary}{cor:consequences},
and $F$ is an ideal by \namedref{Theorem}{thm:containment}.
\namedref{Theorem}{thm:even-ring} supplies the ring structure, $R^3=0$,
and the isomorphism $\ell$.
In each of the two Frobenius groups, every element outside the common
kernel $F$ lies in a conjugate of a complement of order $2$.
Thus $h$ is an involution under both operations. For every $f\in F$,
the elements $h+f$ and $h\cdot f$ also lie outside $F$, and so
$h+f+h=-f$ and $h\cdot f\cdot h=f^{-1}$. Thus $\lambda_h(h)=h$, $L^2=I$,
and $L\mu_fL=\mu_f^{-1}=I-M_f$, and hence $LM_fL=-M_f$.
Since $\lambda_f$ preserves $F$ and $h\notin F$, we have
$\lambda_f(h)\in X\setminus F=F+h$. Thus there is a unique
$D(f)\in F$ such that $\lambda_f(h)=D(f)+h$. In particular,
$
f\cdot h=f+D(f)+h.
$
It follows that
\[
h\cdot(f\cdot h)
  = h+\lambda_h\bigl(f+D(f)+h\bigr)
  = h+\lambda_h\bigl(f+D(f)\bigr)+\lambda_h(h)
  = h+L\bigl(f+D(f)\bigr)+h,
\]
where the last equality uses $f+D(f)\in F$ and $\lambda_h(h)=h$. Take $u=L(f+D(f))$.
Since $h+u+h=-u$ while
$h\cdot f\cdot h=f^{-1}$, we have
$f^{-1}=-L\bigl(f+D(f)\bigr).
$
Applying $L$ and using $L^2=I$ yields $D(f)=-L(f^{-1})-f$.

On $F$ the multiplicative group law is $f\cdot g=f+g+f*g$.
Taking $g=-f+f*f$ and using distributivity, we obtain
$
f\cdot g=(f*f)-(f*f)+f*(f*f)=0,
$
since $R^3=0$. Thus $f^{-1}=-f+f*f$ and hence
$
D(f)=L(f)-L(f*f)-f.
$
Finally, extend $\ell$ by sending
the multiplicative reflection $h$ to the additive reflection $h$.
This identifies the two generalized dihedral groups.
\end{proof}

Call $(R,L)$ \textit{admissible} if $R$ is a nonzero finite commutative ring of
odd order, $R^3=0$, and $L\in\operatorname{Aut}(R,+)$ satisfies
$L^2=I$ and $LM_fL=-M_f$ for all $f\in R$.
These identities imply
\begin{equation}
\label{eq:inv-product-L}
L(f*g)=-f*L(g)=-L(f)*g,\qquad L(f)*L(g)=f*g.
\end{equation}

To see how the multiplication table in the next proposition arises,
start with a brace as in \namedref{Theorem}{thm:inv-structure} and write
its elements in additive coordinates as $u+ih$, with $u\in F$ and
$i\in C_2$. We use the representatives $0,1$ and add indices
modulo $2$. The quotient map $\pi:X\to X/F\cong C_2$ satisfies
$\pi(u+ih)=i$. Since both operations on $X/F$ are addition modulo $2$,
$
\pi\bigl((u+ih)\cdot(v+jh)\bigr)=i+j.
$
Thus there is a unique $w_{ij}(u,v)\in F$ such that
$
(u+ih)\cdot(v+jh)=w_{ij}(u,v)+(i+j)h.
$

When $i=0$, we have $u\cdot v=u+v+u*v$, while
$
u\cdot(v+h)
 = u+\lambda_u(v)+\lambda_u(h)
 = u+(v+u*v)+D(u)+h
 = \bigl(L(u-u^2)+v+u*v\bigr)+h,
$
where the last equality follows from the commutativity of $(F,+)$
and the identity $u+D(u)=L(u-u^2)$. Next suppose that $i=1.$ Then, for $x\in F$ and
$j\in C_2$, we have
$
h\cdot(x+jh)=h+L(x)+jh=-L(x)+(1+j)h,
$
since $\lambda_h(h)=h$. In particular, taking $x=-L(u)$ and $j=0$
gives $u+h=h\cdot(-L(u))$. Hence
$
(u+h)\cdot(v+jh)
 =h\cdot\bigl((-L(u))\cdot(v+jh)\bigr),
$
so that $w_{1j}(u,v)=-L\bigl(w_{0j}(-L(u),v)\bigr)$. Using \eqref{eq:inv-product-L} in this identity gives
the two entries for $i=1$ in the table below.

\begin{proposition}[Construction and reconstruction]
\label{prop:inv-construction}
Let $(R,L)$ be admissible and write $G=\operatorname{Dih}(R,+)$
in coordinates $(u,i)\in R\times C_2$.
Define $(u,i)\cdot(v,j)=(w_{ij},i+j)$, where $u^2=u*u$ and
\[
\begin{array}{c|cc}
w_{ij} & j=0 & j=1 \\ \hline
i=0 & u+v+u*v    & L(u-u^2)+v+u*v \\
i=1 & u-L(v)-u*v & L(u-v)+u^2-u*v
\end{array}
\]
Then $X(R,L)=(G,+,\cdot)$ is a bi-Frobenius skew brace with
common kernel $R\times\{0\}$ and complements of order $2$.
Every finite bi-Frobenius skew brace with complements of order $2$
arises in this way.
\end{proposition}

\begin{proof}
We first construct a regular action on $G$ and then show that
its image lies in $\operatorname{Hol}(G)$.

For $f,g\in R$, define $f\circ g=f+g+f*g$.
Since $R^3=0$, this makes $(R,\circ)$ an abelian group with
identity $0$ and inverse $f^{-1_\circ}=-f+f^2$.
Let $M=\operatorname{Dih}(R,\circ)$ and let $h$ be its standard
reflection. Every element of $M$ has a unique expression $h^if$,
where $f\in R$ and $i\in C_2$.

Put $P=-L$. Since $P^2=I$, we have a bijection
$\rho\colon M\to G$ given by
\[
  \rho(f)=(f,0),\qquad \rho(hf)=(P(f),1)
  \qquad(f\in R).
\]
Let $M$ act on $G$ by $T_m(\rho(x))=\rho(mx)$ for $m,x\in M$.
This action is regular, since for any $x,y\in M$ there is a unique
$m\in M$ with $T_m(\rho(x))=\rho(y)$, namely $m=yx^{-1}$.
As $R$ and $h$ generate $M$, it suffices to show that $T_f$ and
$T_h$ belong to $\operatorname{Hol}(G)$ for every $f\in R$.

Fix $f\in R$ and write $M_f(v)=f*v$ and $\mu_f=I+M_f$.
Left multiplication by $f$ in $(R,\circ)$ is given by
$A_f(v)=f\circ v=f+\mu_f(v)$ for $v\in R$.
We compute $T_f$ on the two cosets of $R\times\{0\}$ in $G$.
Since $(v,0)=\rho(v)$, we have
\[
  T_f(v,0)=\rho(f\circ v)=(f+\mu_f(v),0).
\]

For the other coset, put $g=P(v)$. Then $\rho(hg)=(v,1)$.
Since $fh=hf^{-1_\circ}$ in $M$, we have
$f(hg)=h(f^{-1_\circ}\circ g)=hA_f^{-1}(g)$.
Applying $\rho$, we obtain
\[
  T_f(v,1)=\rho\bigl(hA_f^{-1}(g)\bigr)
           =\bigl(P(A_f^{-1}(P(v))),1\bigr).
\]
Now $A_f^{-1}(x)=f^{-1_\circ}+\mu_f^{-1}(x)$.
Since $M_f^2=0$ and $LM_fL=-M_f$, we have
\[
  \mu_f^{-1}=I-M_f,\qquad
  P\mu_f^{-1}P=L(I-M_f)L=I+M_f=\mu_f.
\]
Thus $T_f(v,1)=\bigl(P(f^{-1_\circ})+\mu_f(v),1\bigr)$.
Put $d_f=P(f^{-1_\circ})-f$. Combining the two formulas gives
\[
  T_f(v,j)=(f,0)+\alpha_f(v,j),\qquad
  \alpha_f(v,j)=\bigl(\mu_f(v)+j d_f,j\bigr).
\]

For any $S\in\operatorname{Aut}(R,+)$ and $d\in R$, the map
$(v,j)\mapsto(S(v)+jd,j)$ is an automorphism of $G$.
Indeed, it acts as $S$ on
$R\times\{0\}$ and sends $(0,1)$ to the involution $(d,1)$,
which also inverts $R\times\{0\}$. Thus the images of the generators
satisfy the defining relations and generate $G$. Taking $S=\mu_f$ and
$d=d_f$ gives $\alpha_f\in\operatorname{Aut}(G)$, and hence
$T_f\in\operatorname{Hol}(G)$.

Finally, left multiplication by $h$ interchanges $f$ and $hf$.
Since $P=-L$ and $P^2=I$, we obtain
\[
  T_h(v,j)=(P(v),1+j)=(0,1)+(L(v),j).
\]
The map $(v,j)\mapsto(L(v),j)$ is an automorphism of $G$ by
the same argument with $S=L$ and $d=0$.
Thus $T_h\in\operatorname{Hol}(G)$ as well.

By \cite[Theorem~4.2]{GV}, this regular action gives a skew brace
on $G$. Since $T_m(0,0)=\rho(m)$, the map $\rho$ identifies $M$
with its multiplicative group. Both groups are generalized
dihedral with common kernel $R\times\{0\}$ of odd order, and hence
both are Frobenius. On the kernel the multiplication is $\circ$,
and the formula for $T_h$ gives $\lambda_h|_R=L$. The calculation
preceding the proposition now gives the stated table.

Conversely, \namedref{Theorem}{thm:inv-structure} associates an
admissible pair $(R,L)$ to every such brace. The same coordinate
calculation identifies it with $X(R,L)$.
\end{proof}

If $u*v=0$ for all $u,v\in R$, write $X(T,L)$
for $X(R,L)$, where $T=(R,+)$.

\begin{theorem}[Isomorphism criterion]\label{thm:inv-isomorphism}
The braces $X(R,L)$ and $X(R',L')$ are isomorphic if and only if
there is a ring isomorphism $\theta:R\to R'$ with
$\theta L=L'\theta$.
\end{theorem}

\begin{proof}
Let $\phi:X(R,L)\to X(R',L')$ be a brace isomorphism.
Its restriction to $R$ is a ring isomorphism onto $R'$.
Let $h=(0,1)$ and $h'=(0,1)$ be the standard reflections
of $X(R,L)$ and $X(R',L')$, respectively.
Since $\phi(R)=R'$ and $R'$ has index $2$, we may write
$\phi(h)=g\cdot h'$ with $g\in R'$.
Conjugation by $h'$ inverts $(R',\cdot)$, and so
$[a,h']_\cdot=a\cdot a$ for $a\in R'$.
Squaring is bijective on this abelian group of odd order.
Choose $a$ with $[a,h']_\cdot=g$. Then
$\phi(h)=a\cdot h'\cdot a^{-1}$.
Put $\mu'_a=\lambda'_a|_{R'}$. Since $\phi$ is a brace isomorphism,
$\phi L\phi^{-1}=\lambda'_{\phi(h)}|_{R'}=\mu'_aL'(\mu'_a)^{-1}$
on $R'$.
As $(R')^3=0$, the additive automorphism $\mu'_a=I+M'_a$ satisfies
$\mu'_a(u*v)=u*v=\mu'_a(u)*\mu'_a(v)$.
Hence $\theta=(\mu'_a)^{-1}\circ(\phi|_R)$ is a ring isomorphism
with $\theta L=L'\theta$.
Conversely, suppose that $\theta:R\to R'$ is a ring
isomorphism satisfying $\theta L=L'\theta$.
Define $\phi(u,i)=(\theta(u),i)$.
Clearly, $\phi$ is a bijection preserving addition.
Since $\theta$ preserves the ring operations and
$\theta L=L'\theta$, each entry of the multiplication
table in \namedref{Proposition}{prop:inv-construction} satisfies
$
\theta(w_{ij}(u,v))
=w'_{ij}(\theta(u),\theta(v)),
$
where $w'_{ij}$ denotes the corresponding entry
for $(R',L')$. Thus $\phi$ also preserves
multiplication and is a brace isomorphism.
\end{proof}

\begin{theorem}[Parametrization by symmetric biadditive maps]
\label{thm:inv-bilinear}
Finite bi-Frobenius skew braces with complements of order $2$ are
classified by quadruples $(A,B,\alpha,\beta)$, where $A,B$ are
finite abelian groups of odd order with $A\oplus B\ne 0$, and
$\alpha:A\times A\to B$, $\beta:B\times B\to A$ are symmetric
biadditive maps satisfying
\begin{equation}\label{eq:inv-bilinear-conditions}
\alpha(\beta(b,b'),a)=0,\qquad \beta(\alpha(a,a'),b)=0
\qquad(a,a'\in A,\ b,b'\in B).
\end{equation}
The corresponding brace is $X(R,L)$, where $R=A\oplus B$,
$(a,b)*(a',b')=(\beta(b,b'),\alpha(a,a'))$ and
$L(a,b)=(a,-b)$. Two quadruples give isomorphic braces if and only if there are
group isomorphisms $u:A\to A'$ and $v:B\to B'$ such that
$v\circ\alpha=\alpha'\circ(u\times u)$ and
$u\circ\beta=\beta'\circ(v\times v)$.
\end{theorem}

\begin{proof}
For an admissible pair, coprime action gives
$R=A\oplus B$ with $A=C_R(L)=\ker(L-I)$ and $B=[R,L]=\ker(L+I)$.
Indeed, $(L-I)R\subseteq\ker(L+I)$ and $L-I$ acts as multiplication
by $-2$ on $\ker(L+I)$, which has odd order.
\namedeqref{Equation}{eq:inv-product-L} gives $A*B=0,\allowbreak\; A*A\subseteq B,\allowbreak\; B*B\subseteq A.$ Indeed, for $a\in A,b\in B$, it gives both $L(a*b)=a*b$ and
$L(a*b)=-a*b$.
The restrictions of $*$ give $\alpha,\beta$, and $R^3=0$ gives
\eqref{eq:inv-bilinear-conditions}.

Conversely, the multiplication on $R=A\oplus B$
is commutative and biadditive, since $\alpha$ and $\beta$ are symmetric
and biadditive.
Its triple products have coordinates
$\beta(\alpha(a,a'),b'')$ and $\alpha(\beta(b,b'),a'')$.
Both vanish, and so the product is associative and $R^3=0$.
The formula for $L$ directly gives $L^2=I$ and $LM_xL=-M_x$.

Finally, an additive isomorphism $\theta$ with $\theta L=L'\theta$
sends $A$ onto $A'$ and $B$ onto $B'$. It has the form $u\oplus v$
and preserves multiplication exactly when the stated compatibility
equations hold. The isomorphism criterion now follows from
\namedref{Theorem}{thm:inv-isomorphism}.
\end{proof}

\subsection{Structural properties and class counts}\label{subsec:involutory-counts}

\begin{theorem}[Structural types]\label{thm:inv-types}
Let $X=X(R,L)$, with $(R,L)$ admissible as above. Then:
\begin{enumerate}
\item $X$ is bi-skew if and only if $L$ fixes $R^2$ pointwise.

\item $X$ is two-sided if and only if $R^2=0$.
Consequently every two-sided brace in this family is bi-skew.
\item \leavevmode\hypertarget{part.inv-types.3}{}The following conditions are equivalent: $X$ is
$\lambda$-homomorphic; $X$ is right nilpotent; $X$ is left
nilpotent; $X$ is strongly nilpotent; $X$ is trivial.
They hold exactly when $R^2=0$ and $L=I$.
\item Every $X$ is supersolvable. Its derived length, for a series
with trivial abelian factors, is $2$ if $R^2=0$ and $3$ otherwise.
Its two groups always have derived length $2$.
\end{enumerate}
\end{theorem}

\begin{proof}
By \namedref{Lemma}{lem:lambda-types}, $X$ is bi-skew exactly when
each $\lambda_x$ preserves multiplication. Indeed, comparing
$\lambda_x(y\cdot z)=\lambda_x(y)+\lambda_x\lambda_y(z)$ with
$\lambda_x(y)\cdot\lambda_x(z)$ gives the identity in that lemma.
For $f\in R$, put $\mu_f=I+M_f$ and
$
\eta(f)=f+D(f)=L(f-f^2),
$
where $D$ is as in \namedref{Theorem}{thm:inv-structure}.
Thus $f\cdot h=\eta(f)+h$.
The restrictions $\mu_f$ are ring automorphisms because $R^3=0$.
Since $\lambda_h$ is additive, it preserves multiplication on $R$
exactly when $L$ is a ring automorphism. By \eqref{eq:inv-product-L},
this holds precisely when $L$ fixes $R^2$ pointwise. In that case
$L\eta(f)=\eta(Lf)$, and hence
$\lambda_h(f\cdot h)=L(f)\cdot h$.
Since $\lambda_h(h)=h$, this proves multiplicativity on $X$.

For $f\in R$, the map $\mu_f=\lambda_f|_R$ is an
automorphism of $(R,\circ)$ and $\lambda_f(h)$ is
a multiplicative reflection. Hence these images of
$R$ and $h$ determine an automorphism of $(X,\cdot)$.
It remains to check that this automorphism agrees
with $\lambda_f$ on every $u\cdot h=\eta(u)+h$.
Multiplicativity is equivalent to
$\mu_f\eta(u)+D(f)=\eta(\mu_f u)+\mu_{\mu_f u}D(f)$.
Subtracting the right side from the left and using $R^3=0$
gives $f*L(u)-L(f*u)-u*(L(f)-f)=(I-L)(f*u)$
by \eqref{eq:inv-product-L}.
Thus every lambda map is a multiplicative automorphism exactly
when $L$ fixes $R^2$, proving the bi-skew criterion.

If $X$ is two-sided, multiplicative conjugation by $h$ is additive
by \cite[Proposition~2.3]{TrappTwo}. Its restriction to $R$ is
$f\mapsto f^{-1}=-f+f^2$. Additivity forces $2f*g=0$,
and hence $R^2=0$. Conversely, suppose $R^2=0$ and write $c_x$
for multiplicative conjugation by $x$. On $R$, $c_h$ acts by
inversion and each $c_f$ with $f\in R$ acts trivially. Since
$u+h=L(u)\cdot h$ and $c_f(h)=(2f)\cdot h$, we have
$c_h(u+h)=-u+h$ and $c_f(u+h)=u+2L(f)+h$.
Thus $c_h$ and $c_f$ are additive automorphisms of
$\operatorname{Dih}(R,+)$. By \cite[Proposition~2.3]{TrappTwo},
$X$ is two-sided.

For \hyperlink{part.inv-types.3}{(3)}, if $L=I$, admissibility and odd order force $R^2=0$,
and the brace is trivial. Otherwise $B=[R,L]=\ker(L+I)$ is nonzero.
Since $[B,L]=2B=B$, we have $B\leq X*B$, and so every left term
contains $B$. For $b\in B$ we have $b*h=D(b)$ and
$D(b)-D(-b)=-4b$. Thus $B\leq B*X$, and so every right term contains
$B$ as well. Neither series terminates. A
$\lambda$-homomorphic brace is right nilpotent by
\namedref{Lemma}{lem:lambda-types}, and strong nilpotency implies left
nilpotency. This proves all equivalences.

Finally, $[X,X]_+=[R,h]_+=2R=R$ since $h$ inverts $(R,+)$.
As $X/R$ is trivial, the derived ideal of $X$ is $R$.
On both $R^2$ and $R/R^2$, every $\lambda_f$ with $f\in R$
acts trivially since $R^3=0$, and $\lambda_h$ acts as $L$.
As $L^2=I$ and both groups have odd order, each splits into its
$+1$ and $-1$ summands. Refine these summands by series with
prime-order factors and lift to $R$. The resulting subgroups
are $\lambda$-invariant and normal in both groups, since $R$ is
abelian under both operations and $h$ acts by inversion in each.
Appending $X$ gives a series of ideals with prime-order factors.
The derived ideal of $R$ is $R^2$ and that of $R^2$ is zero.
This gives the asserted derived length.
The two groups of $X$ are nonabelian generalized dihedral groups
on an abelian group, hence have derived length $2$.
\end{proof}

For fixed $A,B$, counting these classes amounts to determining the
orbits of the pairs $(\alpha,\beta)$ under
$\operatorname{Aut}(A)\times\operatorname{Aut}(B)$.

\begin{corollary}[Zero kernel product and cyclic kernels]
\label{cor:inv-zero-product}
The braces with complements of order $2$ and $F*F=0$ are classified
by pairs $(T,[L])$, where $T$ is a nonzero finite abelian group of odd
order and $[L]$ is a conjugacy class of automorphisms with $L^2=I$.
The pair $(T,[I])$ gives the trivial brace on $\operatorname{Dih}(T)$.
For fixed
$T\cong\bigoplus_{p,a}(C_{p^a})^{r_{p,a}}$, their number is $\prod_{p,a}(r_{p,a}+1).$ In particular, it is $d+1$ for $T=C_p^d$.

For a cyclic additive common kernel, $F*F=0$ holds.
Thus, for odd $n>1$, the bidihedral skew braces of order $2n$ are
parametrized by $k^2\equiv1\pmod n$ and number $2^{\omega(n)}$.
This recovers the odd-$n$ case of \cite[Theorem~1.1]{KT}.
\end{corollary}

\begin{proof}
For a zero-product ring on $T$, every additive $L$ with $L^2=I$ is
admissible. \namedref{Theorem}{thm:inv-isomorphism} gives the conjugacy
criterion. The construction is trivial for $L=I$.
Conjugacy classes of $L$ correspond to ordered decompositions
$T=\ker(L-I)\oplus\ker(L+I)$, up to the two summands' isomorphism types.
For each elementary divisor $p^a$, choose how many of its $r_{p,a}$
copies belong to the plus summand. These independent choices give
the product formula.

For $T=C_n$, \namedref{Proposition}{prop:cyclic-kernel-pairs} gives
$F*F=0$, and conjugacy is trivial. Thus $L(f)=kf$ with
$k^2\equiv1\pmod n$.
There are two choices on each odd prime-power factor. The Chinese
remainder theorem gives $2^{\omega(n)}$ choices altogether.
\end{proof}

\begin{remark}
For $m=2$, the cyclic models of \namedref{Theorem}{thm:cyclic} have
$v=-1$ and $s_p=1$ for every $p\mid n$. Thus $k:=v_S=1-2e_S$
satisfies $k^2=1$.
Their formulas agree with $X(C_n,L)$ for $L(f)=kf$ in
\namedref{Corollary}{cor:inv-zero-product}.
Thus the two classifications agree on their common bidihedral cases.
\end{remark}

\begin{example}\label{ex:inv-nonzero}
Let $p$ be an odd prime and let $R$ have basis $e,f$ over $\bF_p$,
with $e*e=f$ and all other basis products zero. In this basis put
$L_+=\operatorname{diag}(1,-1)$ and $L_-=-L_+$. Both pairs
$(R,L_\pm)$ are admissible since $M_f=0$ and
$L_\pm M_e L_\pm=-M_e$.
Here $R^2=\bF_p f$ is fixed pointwise by $L_-$ and inverted by
$L_+$. By \namedref{Theorem}{thm:inv-types}, only $X(R,L_-)$ is bi-skew.
Neither brace is two-sided, and both have brace-derived length $3$.
\end{example}

\begin{corollary}\label{cor:order-two-p-square}
For every odd prime $p$, there are exactly seven isomorphism
classes of bi-Frobenius skew braces of order $2p^2$.
Two have common kernel $C_{p^2}$, and five have common kernel
$C_p^2$.
\end{corollary}

\begin{proof}
Since $\Aut(C_2)=1$, both Frobenius kernels have order $p^2$ and
hence coincide by \namedref{Theorem}{thm:containment}. By \namedref{Theorem}{thm:inv-structure},
both groups are isomorphic to $\operatorname{Dih}(C_{p^2})$ or both
to $\operatorname{Dih}(C_p^2)$. The corresponding diagonal entries
in Crespo's table \cite[Section~5.6]{Crespo} are $2$ and $5$, respectively.
\end{proof}

\begin{corollary}\label{cor:order-two-p-cube}
For every odd prime $p$, there are exactly $22$ isomorphism classes
of bi-Frobenius skew braces of order $2p^3$. The additive common
kernels $C_{p^3}$, $C_{p^2}\oplus C_p$ and $C_p^3$ contribute
$2$, $8$ and $12$ classes, respectively.
\end{corollary}

\begin{proof}
The kernel of a Frobenius group is Hall and has a nontrivial group
of automorphisms. In order $2p^3$ it therefore has order $p^3$.
By \namedref{Corollary}{cor:consequences}, the two kernels coincide.
Write $F=A\oplus B$ for the ordered $+1$ and $-1$ summands of
$L$ in \namedref{Theorem}{thm:inv-bilinear}. For $F=C_{p^3}$,
\namedref{Corollary}{cor:inv-zero-product} gives two classes.

For $F=C_{p^2}\oplus C_p$, the zero product gives four classes,
according to the allocation of the two cyclic factors to $A,B$.
A nonzero product requires both summands. Suppose that
$A=\gen{a}$ has order $p^2$ and $B=\gen{b}$ has order $p$.
Write $\alpha(a,a)=u b$ and $\beta(b,b)=p v a$ with
$u,v\in\bF_p$. The identity $\beta(\alpha(a,a),b)=0$ gives $uv=0$, and
the other condition in \eqref{eq:inv-bilinear-conditions} follows
from $pB=0$. The nonzero coefficient can be made $1$ by changing
the generator of its target. The same argument applies with $A$
and $B$ interchanged, giving $4+2+2=8$ classes.

For $F=C_p^3$, the zero product gives four classes, determined by
$\dim A$. Suppose the product is nonzero and $\dim A=1$,
$\dim B=2$. A nonzero $\beta$ has image $A$ and forces $\alpha=0$.
If only $\alpha$ is nonzero, the square of a generator of $A$ can
be any nonzero vector of $B$, giving one orbit. If only $\beta$
is nonzero, it is a binary symmetric form up to change of basis
and rescaling. There is one rank-one class. In rank two,
diagonalization and rescaling give $\operatorname{diag}(1,d)$.
A change of basis or rescaling multiplies the determinant by a square.
Conversely, rescaling the second basis vector multiplies $d$ by any
prescribed nonzero square. Thus there are two rank-two classes.
We obtain four nonzero-product
classes for these dimensions and four for the reversed dimensions,
giving $4+4+4=12$.
\end{proof}

\section{Summary and open cases}

\namedref{Table}{tab:scope} summarizes the classification. When $\Fm<\Fa$
and $(\Fa,+)$ is noncyclic, the general classification remains open.
For a common elementary abelian kernel $C_p^e$ and complements of odd
prime order $q$, the Frobenius action of the additive complement gives
$\ord_q(p)\mid e$, since its irreducible constituents are nontrivial
and all have dimension $\ord_q(p)$. Put $d=\ord_q(p)$. \namedref{Section}{sec:minimal}
gives a complete classification for $e=d$.
For arbitrary multiples $e$ of $d$,
\namedref{Theorem}{thm:prime-trivial-kernel}
classifies the braces with $(F,+)$ abelian and
$F*F=0$. This includes elementary abelian kernels
for which the irreducible constituents of the additive
complement action are pairwise nonisomorphic
(\namedref{Corollary}{cor:prime-multiplicity-free}).
The case $e=2$ for odd $p,q$ is also covered by
\cite{AB2,CCD}. A general classification for higher
multiples of $d$ and for noncyclic complements
remains open.
\begin{table}[!htbp]
\centering
\footnotesize
\setlength{\tabcolsep}{4pt}
\renewcommand{\arraystretch}{1.02}
\caption{Classification for $n=|\Fa|$, $b=|\Fm|$ and $m=|\Ha|$.
Put $s=n/b$ whenever $b\mid n$.}
\label{tab:scope}
\begin{tabular}{@{}>{\raggedright\arraybackslash}p{.33\textwidth}>{\raggedright\arraybackslash}p{.62\textwidth}@{}}
\toprule
Family & Result or remaining question\\
\midrule
$\Fa<\Fm$ & Impossible by \namedref{Theorem}{thm:containment}.\\
$\Fm<\Fa$, cyclic $(\Fa,+)$ &
A fixed pair occurs exactly when $(\Fm,\cdot)$ is cyclic and $b\mid n$.
It gives $2^{\omega(n)}\varphi(m)s/\rad(s)$ classes
(\namedref{Prop.}{prop:cyclic-kernel-pairs}, \namedref{Thm.}{thm:cyclic-pair-count}).\\
$\Fm<\Fa$, square-free $|X|$ &
The preceding count reduces to $2^{\omega(n)}\varphi(m)$
(\namedref{Prop.}{prop:squarefree-pairs}).\\
$\Fm<\Fa$, noncyclic $(\Fa,+)$ &
Least order $150$ (\namedref{Ex.}{ex:noncyclic-150}). Restrictions in
\namedref{Prop.}{prop:strict}. General classification open.\\
Cyclic common kernel &
$(2\varphi(m))^{\omega(n)}$ classes per additive group. Representatives and counts by type in \namedref{Thms.}{thm:cyclic} and~\ref{thm:cyclic-types}.\\
Order $p^{kd}q$, $k>1$, $d=\ord_q(p)$ &
Common kernel $F$ with $F^{k+1}=0$
(\namedref{Thm.}{thm:prime-kernel-series}).
Classification for abelian $(F,+)$ with $F*F=0$
(\namedref{Thm.}{thm:prime-trivial-kernel}).\\
Order $p^dq$, $d=\ord_q(p)$ &
All classes and type counts (\namedref{Thm.}{thm:minimal-order},
\namedref{Cor.}{cor:minimal-types}).\\
Both complements of order $2$ &
Classification by symmetric biadditive maps (\namedref{Thm.}{thm:inv-bilinear}).

Orders $2p^2$ and $2p^3$ give $7$ and $22$ classes for odd $p$
(\namedref{Cors.}{cor:order-two-p-square} and~\ref{cor:order-two-p-cube}).\\
Remaining common-kernel cases & General classification open.\\
\bottomrule
\end{tabular}
\end{table}
\FloatBarrier

\section*{AI Declaration}
I used both ChatGPT and Claude, relying more heavily on ChatGPT overall.
I used Claude extensively in the early stages of this work and continue
to use it to check the manuscript.

My strategy for ruling out
$F_+<F_\cdot$ was to combine a $2$-Frobenius construction with Mazurov's
fixed-point theorem for Frobenius complements. I developed this argument
with ChatGPT, which also contributed to the bounds, constructions, and
classification results in \namedref{Section}{sec:minimal}. Both models assisted with other
proofs, counting formulas, verification code, and the exposition. I take
full responsibility for the paper.
\medskip

\noindent\textbf{Author address and email.}
Department of Mathematics, Middle East Technical University,
Ankara, Turkey.
\texttt{ercan@metu.edu.tr}

\begingroup
\raggedright
\small
\setlength{\itemsep}{0pt}
\setlength{\parskip}{0pt}
\setlength{\parsep}{0pt}

\endgroup

\end{document}